\documentclass[reqno,10pt]{amsart}
\usepackage[latin2,utf8]{inputenc}

\usepackage{amssymb,amsthm, amsfonts,bbm}
\usepackage{verbatim}
\usepackage{graphicx}
\usepackage{arydshln}
\usepackage{xcolor}
\usepackage{tikz}
\usepackage{marvosym}
\numberwithin{equation}{section}
\numberwithin{figure}{section}
\numberwithin{table}{section}

\newcommand\T{\mathbb{T}}

\renewcommand{\div}{{\rm div}\,}
\newcommand{\dx}{\,{\rm d}x}
\newcommand{\dz}{\,{\rm d}z}

\newcommand{\dt}{\,{\rm d}t}

\newcommand{\un}{\underline}

\renewcommand{\div}{\mbox{\rm div}\;\!}

\def\bea{\begin{equation}\begin{aligned}}
\def\eea{\end{aligned}\end{equation}}

\newtheorem{thm}{Theorem}[section]
\newtheorem{lem}[thm]{Lemma}
\newtheorem{cor}[thm]{Corollary}
\newtheorem{df}[thm]{Definition}
\newtheorem{rmk}[thm]{Remark}

\theoremstyle{plain} 
\newtheorem{theorem}{Theorem}[section]
\newtheorem{proposition}[theorem]{Proposition}

\theoremstyle{plain} 

\title[Weak solutions to the compressible primitive system]{Existence of Weak Solutions to the Three Dimensional Compressible Primitive Equations}

\author{Matthias Hieber}
\address{Matthias  Hieber, Department of Mathematics, Technische Universit\"at  Darmstadt, Schlossgartenstraße 7,  64289 Darmstadt, Germany}
\email {hieber@mathematik.tu-darmstadt.de}

\author{Piotr Bogusław Mucha}
\address{Piotr B. Mucha, Institute of Applied Mathematics and Mechanics, University of Warsaw, Banacha 2, 02-097 Warsaw, Poland}
\email {p.mucha@mimuw.edu.pl}

\date{}

\begin{document}


\begin{abstract}
The existence of weak solutions to the three dimensional compressible primitive equations has been a long standing open problem in fluid dynamics. This article gives an affirmative answer to this question  and gives a proof of the global existence of finite-energy weak solutions to the compressible primitive equations in $\mathbb{T}^2 \times (0,1)$ for pressure laws of the form $p(\rho)=\rho^\gamma$ satisfying  $\gamma >2$. 
\end{abstract}

\maketitle

\section{Introduction}

The primitive equations are widely regarded as a standard model for geophysical flows. They are derived from the Navier--Stokes or
Boussinesq equations under the assumption of hydrostatic balance for the pressure term. The primitive equations
were introduced in a series of articles by Lions, Temam, and Wang~\cite{LTW:92a, LTW:92b, LTW:95} and have since been the subject of
extensive mathematical investigations. 

The existence of global weak solutions for the {\em incompressible} primitive equations was established by
the aforementioned authors. Their uniqueness remains an open problem to this day. Very recently,
Li, Liu, Titi, and Wang \cite{LLTW:26} showed that weak solutions to the incompressible primitive equations in two space dimensions are indeed unique.
In their pioneering work, Cao and Titi \cite{CT:07} proved the global existence and uniqueness of strong solutions to the incompressible
primitive equations for arbitrarily large initial data in $H^1$. Their result was subsequently extended in
\cite{HK:16,GGHHK:20,GGHHK:20b} to initial data belonging to the critical spaces $B^{2/q}_{qp}$, as well as to continuous initial data subject to
small $L^\infty$-perturbations.

The analysis of the {\em compressible} primitive equations is significantly less developed. It has been an outstanding problem since the 
early 90's 
to determine whether these equations are globally well-posed in the weak or strong sense, respectively.


In this article, we give an affirmative answer to this question and show that the compressible primitive equations in
$\mathbb{T}^2 \times (0,1)$ with pressure laws  of the form $p(\rho)=\rho^\gamma$ for  $\gamma>2$ admit a global finite-energy weak solution in the classical sense of Leray \cite{Leray}. They are  obtained by approximation and compactness methods.

Local and global strong well-posedness for the compressible primitive equations with small initial data was investigated in various
settings by Liu and Titi in \cite{LT:23, LT:20, LT:21}, and more recently by Hieber, Iida, Roy, and Z\"ochling in \cite{HIRZ:25}.
Recently, global strong well-posedness in the two-dimensional setting for arbitrarily large data in $H^{1} \times H^1$ was established in \cite{HJMZ26}.

The existence and uniqueness of weak solutions in the two-dimensional incompressible setting were
first investigated by Bresch, Guill\'en-Gonz\'alez, Kazhikhov, Lemoine, Masmoudi, and {Rodr\'iguez-Bellido} in
\cite{BGMR:03, BKL:04}. Note that only partial answers to the uniqueness problem were obtained in these works.
For the existence of weak solutions in the two-dimensional compressible setting, we refer to the work of Gatapov and
Kazhikhov \cite{GK:05}.

Let us compare these  results with the situation for the compressible Navier--Stokes equations. Concerning weak solutions, we refer to the
classical works of Lions \cite{PLL98} and Feireisl \cite{F:04} and for recent progress concerning also anisotropic stress tensors to 
the result  by Bresch and Jabin \cite{BJ}. The result  by Matsumura and Nishida \cite{MN:83} is a classical reference for strong solutions. In the specific case of two spatial dimensions, let us emphasize the contribution of Hoff \cite{Hof:02} and, more recently, that of
Danchin and Mucha \cite{DM:23}. The latter authors established strong, global well-posedness of the two-dimensional compressible 
Navier--Stokes equations provided that one of the two Lam\'e parameters is large and that the pressure satisfies the relation $p=c\varrho$ for some constant $c$.

Let us also note that the existence of weak solutions in the case of degenerate viscosities was studied in \cite{LT:weak, DJW:20}.
The uniqueness of weak solutions possessing strong regularity properties has been addressed for the two-dimensional compressible primitive equations
in \cite{JMW:18}. 

In this article,  we answer a longstanding open problem concerning the compressible primitive equations in three dimensions. We show that this system admits indeed a global weak solution. Let us formulate the problem and our solution here precisely. 

Let $G=\mathbb T^2$ and $\Omega=G\times(0,1)$ and set  $x=(x_1,x_2) \in G$ for the horizontal variable and $z\in(0,1)$ for the
vertical one. Let $T>0$ and $\gamma\ge 1$. We consider the compressible primitive equations in $\Omega$ given by 
\begin{equation}\label{eq:primitive-original}
\left\{
\begin{aligned}
\partial_t\rho+\div(\rho u)&=0,
&& (t,x,z)\in(0,T)\times\Omega,\\[5pt]
\rho(\partial_tv+u\cdot\nabla v) -\mu\Delta v -\mu'\nabla_H\div_Hv
+\nabla_H\rho^\gamma &=0, && (t,x,z)\in(0,T)\times\Omega,\\[5pt]
\partial_z\rho &=0, && (t,x,z)\in(0,T)\times\Omega,
\end{aligned}
\right.
\end{equation}
where $u=(v,w)$, $v:(0,T)\times\Omega\to\mathbb R^2$, and
$w:(0,T)\times\Omega\to\mathbb R$. Assume that the Lam\'e coefficients satisfy the condition $\mu>0$ and $\mu+\mu'>0$.
The system is complemented by the boundary conditions 
\begin{equation}
\label{eq:boundary-conditions}
    v|_{z=1}=0,
    \qquad
    \partial_zv|_{z=0}=0,
    \qquad
    w|_{z=0,1}=0,
\end{equation}
as well as by initial conditions $\rho(0)=\rho_0$ and $v(0)=v_0$.

In this article, we show that the compressible primitive equations \eqref{eq:primitive-original}
subject to \eqref{eq:boundary-conditions} admit a global finite-energy weak solution for initial data
$\rho_0 \in L^\gamma$ and $\sqrt{\rho_0}v_0 \in L^2$, provided that $\gamma>2$.
For a precise definition of a weak solution to the compressible primitive equations, we refer to 
Definition \ref{def:weak-solution} below.

Roughly speaking, since $\rho$ is independent of $z$, setting
$\xi(t,x)=\rho(t,x,z)$, we construct, for finite-energy initial data possibly containing
vacuum, a global finite-energy weak solution satisfying
\[
    \xi\in
    L^\infty(0,T;L^\gamma(\mathbb T^2))
    \cap
    L^{\gamma+1}((0,T)\times\mathbb T^2), \quad 
\sqrt{\xi}\,v
    \in L^\infty(0,T;L^2(\Omega)),
    \quad
    v\in L^2(0,T;H^1(\Omega)),
\]
as well as the renormalized continuity equation. The restriction $\gamma>2$ arises naturally from the
horizontal integrability condition for $\xi$, 

The proof of our main result is based on the regularized system
\begin{equation}\label{PRIM-ep}
\left\{
\begin{aligned}
&\partial_t \xi + \div_H(\xi \un v)
=
\varepsilon \Delta_H \xi,
\\
&\xi(\partial_t v + u\cdot\nabla v)
-\Delta v
-\nabla_H\div_H v
+\nabla_H\bigl(\xi^\gamma+b\xi^\Gamma\bigr)
+\varepsilon\nabla_H\xi\cdot\nabla_Hv
=0,
\end{aligned}
\right. 
\end{equation}
involving the three parameters $\varepsilon>0$, $b>0$, and $\Gamma>4$. 
We first introduce artificial horizontal diffusion in the continuity
equation and an artificial pressure of the form
$p_b(\xi)=\xi^\gamma+b\xi^\Gamma$ with $\Gamma>4$.
For fixed $\varepsilon>0$ and $b>0$, we use a $N$-dimensional Galerkin
approximation for the horizontal velocity. Energy estimates
provide global bounds and allow the $N$ -- Galerkin dimension to tend to
infinity. Keeping $b>0$ fixed, a Bogovskii-type argument then yields the
higher integrability required to remove the artificial diffusion
$\varepsilon$. At this stage, the sequential stability mechanism described in detail in Section \ref{sec:sequential-stability}, 
yielding 
strong compactness of the density becomes crucial. Finally, estimates
independent of $b$ allow us to remove the artificial pressure and to obtain
a solution corresponding to the physical pressure $\xi^\gamma$.

Let us now comment at this point on the main difficulty concerning the sequential stability of finite-energy
solutions. As in the theory of compressible viscous flows, strong
compactness of the density is obtained through an effective-viscous-flux
argument, see \cite{F:04}. The primitive structure, however, produces an additional
contribution to the effective viscous flux, which is absent in the setting of the two-dimensional compressible Navier--Stokes equations. Indeed, after decomposing $v$ as $v=\un v+\widetilde v$, where $\int_0^1\widetilde v\,dz=0$,
the vertically averaged horizontal convection contains the fluctuation
tensor
\begin{equation}
\label{eq:intro-fluctuation-tensor}
    \xi\int_0^1
    \widetilde v\otimes\widetilde v\,\dz .
\end{equation}
Let us emphasize that the corresponding contribution to the effective viscous flux is not sufficiently compact to ensure weak convergence.

Our crucial observation here is that this lack of compactness nevertheless has a particular
structure. To describe  this structure, let $\phi$ be the horizontal potential associated with the
density, i.e.,
$\Delta_H\phi=\xi-h$, where $h$ denotes the conserved mean density, and let $U$ be a
space--time regularization of the velocity fluctuation. After separating
compact lower-order contributions, the defect coming from the comparison of weak limits generated by
\eqref{eq:intro-fluctuation-tensor} is represented by
\begin{equation}
\label{eq:intro-positive-defect}
    \int_0^1
    \left(
    \overline{
    |\nabla_H(U\cdot\nabla_H\phi)|^2
    }
    -
    |\nabla_H(U\cdot\nabla_H\phi)|^2
    \right)\,\dz .
\end{equation}
Rather than vanishing, this quantity is non-negative by weak lower
semicontinuity. It can therefore be combined with the monotonicity
defect of the pressure. This favorable sign is the mechanism that
ultimately allows us to deduce  almost-everywhere convergence and hence strong convergence of the density.

A second difficulty of the proof of our main result is that the regularity properties provided by the equations
affect  only the density and the momentum, but not the time derivative of
the velocity itself. For a given sequence $(v_n)$, we then first perform  a regularization $(v_n)_{\tau,h}$ in the 
variables $t$ and $x$ by   mollifiers  and remove the regularization  later on by a   
weighted compactness argument  for approximate  sequences $(v_n)_{\tau,h}$ of the form  
\[
    \int_0^T\int_{\mathbb T^2}
    \xi_n
    \int_0^1
    |v_n-(v_n)_{\tau,h}|^2\,\dz\dx\dt
    \longrightarrow0.
\]
Combining this   with a uniform bound,  
the above convergence allows us to handle  the  term (\ref{eq:intro-fluctuation-tensor}). 

Note that the latter  step is inspired  by techniques developed by  Bresch and Jabin \cite{BJ}, as well as by  
Chaudhuri, Mucha and Zatorska.  \cite{ChMZ}.


This article  is organized as follows. In
Section \ref{sec:main} we introduce the weak formulation of the system and
state our main existence theorem. Our approximation
strategy is describe in following sections as follows. The central sequential stability mechanism, including in particular the
non-negative fluctuation defect, is developed in
Section~\ref{sec:sequential-stability}. Approximate solutions are constructed
in Section~\ref{sec:construction}. Sections~\ref{sec:bogovskii-epsilon}
and~\ref{sec:epsilon-limit} are devoted to the uniform
Bogovskii estimate and to the passage $\varepsilon\to0$.
The artificial pressure is finally removed in
Section~\ref{sec:b-limit}. The weighted compactness argument used in the
two limiting procedures is proved in
Appendix~\ref{sec:weighted-compactness}.

\subsection*{Acknowledgment:} Matthias Hieber acknowledges the support by the German Science Foundation DFG through the 
DFG Research Unit FOR5528. Piotr B. Mucha has been partly
supported by the Narodowe Centrum Nauki (NCN) Grant No. 2022/45/B/ST1/03432 (OPUS). 

\subsection*{
AI Declaration:} The novel elements of the proof were created entirely by the authors in a traditional manner. LLMs were used merely for rephrasing and smoothing out the language. All sections have been read by the authors, and the final proofreading was carried out solely by them.

\section{Preliminaries and Main Result}\label{sec:main}
\noindent
Let us start by considering system \eqref{eq:primitive-original}. We note first that, since $\partial_z\rho=0$, the density $\rho$ is independent of $z$. Setting 
\[
    \xi(t,x):=\rho(t,x,z)
    \quad \mbox{ and } \quad  
    \un v(t,x):=\int_0^1v(t,x,z)\,\dz, \quad t>0, x \in \mathbb{T}^2,
\]
and defining   the fluctuation $\widetilde v$ of $v$ by $\widetilde v:=v-\un v$, we see that
\begin{equation}
\label{eq:velocity-fluctuation}
    \int_0^1\widetilde v\,\dz=0.
\end{equation}
Integrating the continuity equation with respect to $z$ and taking into account the boundary condition $w|_{z=0,1}=0$, yields
\begin{equation}
\label{eq:averaged-continuity}
    \partial_t\xi+\div_H(\xi\un v)=0.
\end{equation}
Subtracting \eqref{eq:averaged-continuity} from the full continuity equation
gives
\begin{equation}
\label{eq:vertical-flux}
    \xi w
    =
    -\int_0^z\div_H(\xi\widetilde v)\,\dz'.
\end{equation}
With this notation the system \eqref{eq:primitive-original} takes the form
\begin{equation}\label{PRIM}
\left\{
\begin{aligned}
\partial_t\xi+\div_H(\xi\un v) &=0, && \\ 
\xi(\partial_tv+u\cdot\nabla v) -\Delta v -\nabla_H\div_Hv +\nabla_H\xi^\gamma &=0, &&
\end{aligned}
\right.
\end{equation}
where $\xi w$ is understood through \eqref{eq:vertical-flux}. For simplicity we set  $\mu=\mu'=1$ 
without loss of generality. In addition, we define 
$\nabla_H$ and $\div_H$ as operators acting on  the $x$-coordinates, only.

To explain the regularity properties for weak solutions we are asking for in the following definition, we start with the following energy estimate. 
Let $(\xi,v)$ be a sufficiently smooth solution of \eqref{PRIM}. Then
\begin{equation}
\label{eq:energy-exact}
    \frac{d}{dt}
    \big[
    \frac12\int_\Omega\xi|v|^2\,\dx\dz
    +
    \frac{1}{\gamma-1}\int_G\xi^\gamma\,\dx
    \big] +
    \int_\Omega
    \big(
    |\nabla v|^2+|\div_Hv|^2
    \big)\,\dx\dz
    =0.
\end{equation}
Consequently,
\begin{equation}
\label{eq:basic-energy-bounds}
    \xi\in L^\infty(0,T;L^\gamma(G)),
    \qquad
    \sqrt\xi\,v\in L^\infty(0,T;L^2(\Omega)),
    \qquad
    v\in L^2(0,T;H^1(\Omega)).
\end{equation}
In fact, testing the momentum equation by $v$, rearranging the kinetic terms by the continuity equations and integrating by parts by taking into account  the boundary conditions \eqref{eq:boundary-conditions} yields  \eqref{eq:energy-exact}.
We further need information about integrability properties of the density $\rho$. 

\begin{lem}
\label{lem:bogovskii-exact}
Let $\gamma>2, T>0$  and $(\xi,v)$ be a sufficiently smooth solution of \eqref{PRIM} satisfying 
\eqref{eq:basic-energy-bounds}. Then there exists a constant $C(T)$ such that 
\begin{equation}
\label{eq:higher-density-exact}
    \int_0^T\int_G\xi^{\gamma+1}\,\dx\,\dt
    \leq C(T),
\end{equation}
where $C(T)$ depends only $T$, the energy bounds and the initial mass.
\end{lem}


\noindent
The  above result is a special case of Lemma \ref{lem:bog} with $b=0$ and $\varepsilon=0$.

We now introduce the notion of weak solution to  \eqref{PRIM}. Note that the regularity class is dictated by the energy bounds described above.  
It is convenient to formulate the initial condition in terms of the
initial horizontal momentum $m_0$ given  by $m_0=\xi_0v_0$.
This formulation remains meaningful also in the presence of vacuum.

\begin{df}\label{def:weak-solution}
Let $\gamma>2$, $T>0$ and let  
\begin{equation}
    \xi\in L^\infty(0,T;L^\gamma(G)) \mbox{ with } \quad \xi \ge 0 \mbox{ and } v \in L^2(0,T;H^1(\Omega;\mathbb R^2))
    \mbox{ such that }
    \sqrt{\xi}\,v\in L^\infty(0,T;L^2(\Omega))
\end{equation}
and $v|_{G\times\{1\}}=0$ in the sense of traces. The pair $(\xi,v)$ is said to be a weak solution of 
system~\eqref{PRIM} on $[0,T]$ with initial data $(\xi_0,m_0)$ provided 
$\xi$ and $v$ are satisfying  the equations 
\begin{equation}\label{weak-cont}
\int_0^T\int_G
\big(
\xi\,\partial_t\phi + \xi\,\un v\cdot\nabla_H\phi \big)\,\dx\,\dt +
\int_G\xi_0\phi(0,\cdot)\,\dx=0
\end{equation}
for all $\phi\in C^\infty_c([0,T)\times G)$ and 
\begin{multline}\label{DF2}
\int_0^T\int_\Omega
\big[
\xi v\cdot\partial_t\Phi
+
(\xi u\otimes v):\nabla\Phi
-
\nabla v:\nabla\Phi
-
\div_Hv\,\div_H\Phi
+
\xi^\gamma\div_H\Phi
\big]\,\dx\dz\dt
+
\int_\Omega
m_0\cdot\Phi(0,\cdot)\,\dx\dz
=0
\end{multline}
for all 
$\Phi\in
    C^\infty_c([0,T)\times\overline{\Omega};\mathbb R^2)$ with 
 $\Phi|_{G\times\{1\}}=0$ and being periodic in the horizontal variables. 
\end{df}

Let us note that $\xi w$ is defined as in \eqref{eq:vertical-flux} and that consequently the convective term in \eqref{DF2} is understood through the identity
\begin{multline}\label{w-term}
\int_\Omega
(\xi u\otimes v):\nabla\Phi\,\dx\dz
=
\int_\Omega
(\xi v\otimes v):\nabla_H\Phi\,\dx\dz
-
\int_\Omega
\xi\widetilde v\otimes v:\nabla_H\Phi\,\dx\dz \\
-
\int_\Omega
\big(
\xi\int_0^z\widetilde v\,\dz'
\big)
\otimes\partial_zv:\nabla_H\Phi\,\dx\dz
+
\int_\Omega
\big(
\xi\int_0^z\widetilde v\,\dz'
\big)
\otimes\nabla_Hv:\partial_z\Phi\,\dx\dz .
\end{multline}

Let us also note that the above definition of a weak solution  is indeed well defined. The only 
terms which need attention   are those containing 
$\xi\int_0^z\widetilde v\,dz'$.
Since the horizontal dimension is two, Sobolev's embedding yields 
$v\in L^2\bigl(0,T;L^q(G;L^2(0,1))\bigr)$ for all  $q<\infty$.
Choosing $q=\frac{2\gamma}{\gamma-2}<\infty$, we obtain
\begin{equation}
\big\|
\xi\int_0^z\widetilde v\,dz'
\big\|_{L^2(0,T;L^2(\Omega))}
\leq
C
\|\xi\|_{L^\infty(0,T;L^\gamma(G))}
\|v\|_{L^2(0,T;L^q(G;L^2(0,1)))} .
\end{equation}
Hence, 
\begin{equation}
    \xi\int_0^z\widetilde v\,dz'
    \in L^2(0,T;L^2(\Omega)),
\end{equation}
and thus  both terms involving $\nabla_Hv$ or $\partial_zv$ in the weak
momentum equation are integrable. This is one of the points where  the
assumption $\gamma>2$ enters our  analysis. No additional regularity on the
vertical velocity $w$ is required.

At this point, it is natural to ask  whether the existence of a weak solution to \eqref{PRIM} also implies the existence of a weak solution to the original problem (\ref{eq:primitive-original}). The answer is affirmative. The only difference concerns the interpretation of the continuity equation. In fact, the following observation, which follows directly from (\ref{weak-cont}) and (\ref{eq:vertical-flux}), clarifies the relation between the two formulations.

\begin{rmk}{\rm 
Assume that $(\xi,v)$ is a weak solution of the system \eqref{PRIM} in the sense of Definition \ref{def:weak-solution}. For $z \in (0,1)$, set
$\rho(t,x,z)=\xi(t,x)$ and let $u=(v,w)$ be given as in \eqref{eq:vertical-flux}. Then $(\rho,v)$ is a weak solution to (\ref{eq:primitive-original}) in the sense that
\begin{equation}\label{weak-cont-org}
\int_0^T\int_\Omega
\left(
\rho\,\partial_t\phi
+
\rho\,u\cdot\nabla \phi
\right)\,\dx\dz\dt
+
\int_\Omega\rho_0\phi(0,\cdot)\,\dx \dz
=0
\end{equation}
for every $\phi\in
    C^\infty_c([0,T)\times\overline{\Omega})$.
Indeed, let $\phi\in
    C^\infty_c([0,T)\times\overline{\Omega})$. For every fixed $z\in(0,1)$, the function $\phi(\cdot,\cdot,z)$ is an admissible test function in (\ref{weak-cont}). Integrating the resulting identity with respect to $z$ and adding (\ref{eq:vertical-flux}), tested against $\partial_z\phi$, namely
\begin{equation}
  \int_0^T\int_\Omega
\left( \xi w \, \partial_z\phi + \xi \widetilde v \cdot \nabla_H \phi \right) \dx\dz\dt=0,
\end{equation}
we recover exactly (\ref{weak-cont-org}).
}
\end{rmk}

We  now in the position to formulate the  main result of this article. 

\begin{thm}[Global existence of finite-energy weak solutions]\label{thm:main}\mbox{}

\noindent
Let $G=\mathbb T^2$, $\Omega=G\times(0,1)$, $\gamma>2$ and $1\leq q < \gamma$.
Assume that $\xi_0\in L^\gamma(G)$ satisfies $\xi \geq 0$, let $v_0:\Omega\to\mathbb R^2$ be measurable such that 
$\sqrt{\xi_0}v_0 \in L^2(\Omega)$ and set $m_0:=\xi_0v_0$.
%
Given $T>0$, the following assertions hold.
\begin{itemize}
\item[a)] There exists a weak solution $(\xi,v)$ to
system~\eqref{PRIM} on $[0,T]$ subject to the 
initial data $(\xi_0,m_0)$.

\item[b)] The density $\xi$ satisfies the additional regularity property 
\begin{equation}
\label{eq:main-density-additional}
    \xi\in
    C([0,T];L^q(G))\cap C_{weak}([0,T];L^\gamma(G))
    \cap
    L^{\gamma+1}((0,T)\times G)
\end{equation}
and the momentum $m:=\xi v$ satifies
\begin{equation}
    \label{eq:momentum-cont}
    \xi v \in C_{weak}([0,T];L^{2\gamma/\gamma+1}(\Omega)).
\end{equation}

\item[c)] The total mass is conserved, i.e., 
\begin{equation}
    \int_G\xi(t,x)\,\dx
    =
    \int_G\xi_0(x)\,\dx
    \qquad\mbox{for all }t\in[0,T],
\end{equation}
and the solution satisfies the energy inequality

\begin{equation}\label{eq:main-energy}
\begin{aligned}
    \frac12
    \int_\Omega
    \xi(\tau)|v(\tau)|^2\,\dx\dz
    & +
    \frac{1}{\gamma-1}
    \int_G
    \xi(\tau)^\gamma\,dx
    +
    \int_0^\tau\int_\Omega
    \left(
    |\nabla v|^2
    +
    |\div_Hv|^2
    \right)\,\dx\dz\dt 
    \\
    &\leq
    \frac12
    \int_\Omega
    \frac{|m_0|^2}{\xi_0}\,\dx\dz
    +
    \frac{1}{\gamma-1}
    \int_G
    \xi_0^\gamma\,\dx
\end{aligned}
\end{equation}
for almost every $\tau\in(0,T)$.
\end{itemize}
\end{thm}

\noindent

\begin{rmk}{\rm 
a) Let us note that the above assumptions on the data $\xi_0$ and $v_0$ imply that  
$\int_\Omega  \frac{|m_0|^2}{\xi_0}\,\dx\dz  <\infty$, where the quotient is set  to be zero for $\{\xi_0=0\}$.  
Hence, we call this condition a  {\em finite-energy condition} for the initial data.

\noindent
b) Let us also remark that the above notion of a solution is indeed a weak solution in the classical sense of Leray \cite{Leray}. 
}
\end{rmk}

Some comments concerning the strategy of our approach are in order at this point.
The proof combines a three-level approximation scheme with a sequential stability argument, the latter providing the main compactness mechanism developed for the given situation.

Our construction is based on the following regularized system
\begin{equation}\label{PRIM-ep2}
\left\{
\begin{aligned}
&\partial_t \xi + \div_H(\xi \un v) = \varepsilon \Delta_H \xi,
\\
&\xi(\partial_t v + u\cdot\nabla v)
-\Delta v
-\nabla_H\div_H v
+\nabla_H\bigl(\xi^\gamma+b\xi^\Gamma\bigr)
+\varepsilon\nabla_H\xi\cdot\nabla_Hv
=0,
\end{aligned}
\right.
\end{equation}
for 
$\varepsilon>0$, $b>0$ and  $\Gamma>4$. Recall that $u=(v,w)$ with $w$ satisfying \eqref{eq:vertical-flux}.
At the $N$-dimensional Galerkin level described in detail below, we additionally regularize the inertia by replacing
$\xi v$ with $(\xi+\varepsilon)v$. The successive limits for 
\[
    N\to\infty,\qquad 
    \varepsilon\to0,\qquad
    b\to0
\]
are carried out in the following sections. More precisely, the proof is organized as follows.

\medskip

\noindent
{\em 1. Sequential stability} [Section \ref{sec:sequential-stability}].
The principal difficulty in the limit procedure is to obtain strong compactness of the density. To this end,
we develop an effective-viscous-flux argument adapted to the structure of the primitive equations. In contrast to the classical compressible Navier--Stokes system, see \cite{F:04}, the vertical fluctuations of the horizontal velocity produce an additional term in the effective flux which, in general, persists in the weak limit. Its principal part, however, leads to a defect of the form
\[
    \overline{
    |\nabla_H(U\cdot\nabla_H\phi)|^2
    }
    -
    |\nabla_H(U\cdot\nabla_H\phi)|^2,
\]
which is non-negative by weak lower semicontinuity. This sign structure, combined with the monotonicity of the pressure, is the key point that allows us to recover strong compactness of the density despite the presence of the additional vertical-fluctuation contribution. The weighted compactness estimate required to remove the space--time mollification of the velocity is established separately in
Appendix~\ref{sec:weighted-compactness}.

\medskip

\noindent
{\em 2. Galerkin approximation} [Section \ref{sec:construction}].
We introduce an artificial horizontal diffusion in the continuity
equation together with an artificial pressure term of the form
\[
    p_b(\xi)=\xi^\gamma+b\xi^\Gamma,
    \qquad
    b>0,\qquad \Gamma>4.
\]
For fixed $\varepsilon>0$ and $b>0$, the horizontal velocity is approximated
in a finite-dimensional Galerkin space. The parabolic continuity equation
preserves positivity of the density, while the energy estimate yields
global-in-time bounds. Passing to the limit in the Galerkin dimension,
$N\to\infty$, gives a solution of the regularized system. At this stage, the terms
which cannot yet be identified strongly are precisely those accompanied by a
factor $\varepsilon$, and they are therefore retained explicitly for the subsequent limit.

\medskip

\noindent
{\em 3. Removal of the artificial diffusion}
[Sections \ref{sec:bogovskii-epsilon} \& \ref{sec:epsilon-limit}].
Keeping $b>0$ fixed, we derive a Bogovskii-type estimate
\[
    \int_0^T\int_G
    \left(
    \xi^{\gamma+1}
    +
    b\xi^{\Gamma+1}
    \right)\,dx\,dt
    \leq C(T)+C(T,b)\sqrt{\varepsilon},
\]
uniformly with respect to $\varepsilon$. This provides the additional
integrability of the density required to apply the sequential stability argument.
We then let $\varepsilon\to0$. The diffusion in the continuity equation
gives rise to an additional non-negative entropy defect, while all terms
carrying an explicit factor $\varepsilon$ vanish. The effective-flux
argument can therefore be closed, yielding almost everywhere, and subsequently strong convergence of the density. In this way we obtain a weak solution with pressure
$p_b(\xi)$.

\medskip

\noindent
{\em 4. Removal of the artificial pressure}
[Section \ref{sec:b-limit}].
Finally, we derive the corresponding estimates independently of $b$ and
pass to the limit $b\to0$. The higher-integrability bound implies
\[
    b\xi^\Gamma\longrightarrow0
    \qquad\mbox{in }L^1((0,T)\times G),
\]
while the sequential stability mechanism provides the strong compactness
needed to identify the physical pressure $\xi^\gamma$. This completes the construction of a
global weak solution of \eqref{PRIM} for every $\gamma>2$.

\section{Sequential stability}
\label{sec:sequential-stability}

This section establishes the compactness mechanism used in the construction
of weak solutions. We consider a sequence of sufficiently regular solutions
satisfying uniformly the a priori bounds of Section \ref{sec:main},
including the higher integrability of the density. The main difficulty is to show the
strong compactness of the density. As in the classical theory of compressible
Navier--Stokes equations, the argument is based on the effective viscous flux.
Here, however, vertical fluctuations of the horizontal velocity generate an
additional term that need not vanish in the weak limit. The key observation is
that the corresponding defect has a favourable sign.

\begin{proposition}\label{thm:sequential-stability}
Let $\gamma>2$, and let $\{\xi^n,v^n\}_{n\in\mathbb N}$ be a sequence of
smooth solutions to \eqref{PRIM} satisfying the a priori estimates of
Section~\ref{sec:main} uniformly in $n$. In particular, assume that
\[
\sup_n\left(
\|\xi^n\|_{L^\infty(0,T;L^\gamma(G))}
+
\|\sqrt{\xi^n}v^n\|_{L^\infty(0,T;L^2(\Omega))}
+
\|v^n\|_{L^2(0,T;H^1(\Omega))}
+
\|\xi^n\|_{L^{\gamma+1}((0,T)\times G)}
\right)<\infty .
\]
Then, up to a subsequence,
\begin{equation}
    \xi^n \rightharpoonup^\ast \xi
    \quad\mbox{in }L^\infty(0,T;L^\gamma(G))
    \quad \mbox{and} \quad 
    v^n\rightharpoonup v
    \quad\mbox{in }L^2(0,T;H^1(\Omega)),
\end{equation}
where
\[
\xi\in L^\infty(0,T;L^\gamma(G))\cap C([0,T];L^1(G))
\quad \mbox{and} \quad 
v\in L^2(0,T;H^1(\Omega)).
\]
Moreover,
\begin{equation}
    \xi^n\to\xi 
    \quad\mbox{ a.e. in }(0,T)\times G \mbox{ \ \ and \ \ } 
    \xi^n v^n\to\xi v
    \quad\mbox{ a.e. in }L^1((0,T)\times\Omega).
\end{equation}
In particular, the pair $(\xi,v)$ is a weak solution of \eqref{PRIM}.
\end{proposition}

\begin{proof}
The proof reduces to establishing strong convergence of the density. We begin
with the continuity equation
\begin{equation}
    \partial_t\xi+\div_H(\xi\un v)=0
\end{equation}
and its renormalized form. In particular,
\begin{equation}\label{eq:renormalized-continuity}
    \partial_t(\xi\ln\xi)
    +\div_H(\xi\ln\xi\,\un v)
    +\xi\div_H\un v=0.
\end{equation}
The aim is to compare the renormalized equation obtained by passing to the weak limit in the sequence with the renormalized equation satisfied by the limiting density. The difference between the two equations is determined by the behaviour of
$T_k(\xi^n)\div_H\un v^n$, where the truncation $T_k$ is defined precisely below. 
The corresponding effective viscous flux is
$$G^n=\div_H\un v^n-(\xi^n)^\gamma$$.

\subsection*{\em Step I: Preliminaries}

For $k\in\mathbb N$, let $T_k$ denote a smooth non-decreasing truncation satisfying
$0\leq T_k(\xi)\leq k+1$, $T_k'(\xi)\geq0$,
and
\begin{equation}
    T_k(\xi)=\xi\quad\mbox{for }0\leq\xi\leq k 
    \mbox{ as well as }
    T_k(\xi)=k\quad\mbox{for }\xi\geq k+1.
\end{equation}
The precise regularisation on $[k,k+1]$ is immaterial.
Let $L_k$ be defined by
$\xi\partial_\xi L_k(\xi)-L_k(\xi)=T_k(\xi)$,
with    $L_k(\xi)
    =
    \xi\int_1^\xi\frac{T_k(s)}{s^2}\,ds$.
The renormalized continuity equation for the $n$-th solution gives
\begin{equation}
    \partial_tL_k(\xi^n)
    +\div_H(L_k(\xi^n)\un v^n)
    +T_k(\xi^n)\div_H\un v^n=0 .
\end{equation}
Passing to the weak limit we obtain
\begin{equation}
    \partial_t\overline{L_k(\xi)}
    +\div_H\bigl(\overline{L_k(\xi)}\,\un v\bigr)
    +\overline{T_k(\xi)\div_H\un v}=0,
\end{equation}
where here and throughout the proof the bar denotes the weak limit of the corresponding sequence.

On the other hand, the limiting pair satisfies the continuity equation and hence its renormalized form,
\begin{equation}
    \partial_tL_k(\xi)
    +\div_H(L_k(\xi)\un v)
    +T_k(\xi)\div_H\un v=0.
\end{equation}
Thus,  the strong convergence problem is reduced to understanding the defect
\begin{equation}
    \overline{T_k(\xi)\div_H\un v}
    -
    T_k(\xi)\div_H\un v .
\end{equation}
Using the effective viscous flux, we write
\begin{equation}\label{eq:decomposition}
\begin{aligned}
\overline{T_k(\xi)}\,\div_H\un v
=
\overline{T_k(\xi)}\,\overline{\xi^\gamma} +
\overline{T_k(\xi)}\,\overline{G},
\quad \mbox{ and } \quad 
\overline{T_k(\xi)\div_H\un v}
=
\overline{T_k(\xi)\xi^\gamma}
+
\overline{T_k(\xi)G}.
\end{aligned}
\end{equation}
We therefore study the effective-flux defect
$\overline{T_k(\xi)G}  -
    \overline{T_k(\xi)}\,\overline G$.
We also repeatedly use the fact that the truncation defect vanishes as
$k\to\infty$. Indeed,
\begin{equation}
    T_k(\xi^n)-T_k(\xi)
    =
    \xi^n+(T_k(\xi^n)-\xi^n)
    -\xi-(T_k(\xi)-\xi),
\end{equation}
and therefore
\bea
    \|\overline{T_k(\xi)}-T_k(\xi)\|_{L^1}
    &=
    \|\overline{T_k(\xi)-\xi}-(T_k(\xi)-\xi)\|_{L^1}
\\
    &\leq
    C\sup_n
    \left(
    |\{\xi^n>k\}|+|\{\xi>k\}|
    \right)^{1-\frac1\gamma}
    \sup_n\|\xi^n\|_{L^\gamma}
    \leq Ck^{-(\gamma-1)}.
\eea
Using in addition the higher integrability
$\xi^n\in L^{\gamma+1}((0,T)\times G)$, we obtain 
\begin{equation}
    \|\,\overline{T_k(\xi)}-T_k(\xi)\,\|_{L^2((0,T)\times G)}
    \longrightarrow0
    \qquad\mbox{as }k\to\infty,
\end{equation}
and consequently
\begin{equation}
    \int_0^T\int_G
    (\overline{T_k(\xi)}-T_k(\xi))
    \div_H\un v\,\dx\dt
    =r_k,
    \qquad r_k\to0.
\end{equation}

To analyze the effective viscous flux, we apply $\div_H$ to the momentum
equation and obtain
\begin{equation}
    -(\mu_0\partial_z^2+\mu_1\Delta_H)
    \bigl[\div_H v-\xi^\gamma\bigr]
    =
    -\div_HD,
\end{equation}
where $D$ is given by 
\begin{equation}
    D=\xi(\partial_tv+u\cdot\nabla v),
\end{equation}
and $\mu_0,\mu_1>0$ denote the corresponding viscosity coefficients, putting finally to be generically equal to one.

The presence of $\partial_z^2$ prevents a direct vertical averaging of this equation due to  the boundary terms. We therefore introduce a vertical cut-off as follows. For $\sigma >0$ let
$\mathbbm{1}_\sigma\in C^\infty_c(0,1)$ satisfy
\begin{equation}
    0\leq\mathbbm{1}_\sigma\leq1,\quad
    \mathbbm{1}_\sigma=1
    \quad\mbox{on }(\sigma,1-\sigma),
\end{equation}
and  $|\partial_z\mathbbm{1}_\sigma|
    \leq \frac{C}{\sigma}$ as well as 
    $|\partial_z^2\mathbbm{1}_\sigma|
    \leq\frac{C}{\sigma^2}$,
with the derivatives supported in the boundary layers
$(0,\sigma)\cup(1-\sigma,1)$.
Multiplying the elliptic equation by $\mathbbm{1}_\sigma$ and integrating in $z$, we obtain
\begin{equation}
    -\Delta_H\int_0^1
    \mathbbm{1}_\sigma
    [\div_Hv-\xi^\gamma]\dz'
    =
    \int_0^1
    \mathbbm{1}_\sigma
    \partial_z^2[\div_Hv-\xi^\gamma]\dz'
    -
    \div_H\int_0^1
    \mathbbm{1}_\sigma D\dz'.
\end{equation}
Integration by parts the first term yields
\begin{equation}\label{eq:G-decomposition}
\begin{aligned}
    G:=\div_H\un v-\xi^\gamma
    =
    &\mathcal E(\sigma)
    +
    (-\Delta_H)^{-1}
    \big(
    \int_0^1
    (\partial_z^2\mathbbm{1}_\sigma)
    (\div_Hv-\xi^\gamma)\dz'
    \big)
\\
    \quad & -
    (-\Delta_H)^{-1}\div_H
    \int_0^1D\mathbbm{1}_\sigma\dz'
    \equiv
    G_0+G_1+G_2 .
\end{aligned}
\end{equation}
Here $G_0=\mathcal E(\sigma)$ contains the contribution of the boundary layers. Since
$\div_Hv-\xi^\gamma
\in
L^{(\gamma+1)/\gamma}((0,T)\times\Omega)$,
the absolute continuity of the integral gives
\begin{equation}
    \|\mathcal E(\sigma)\|_{L^{1+\delta}((0,T)\times G)}
    \leq\omega(\sigma),
    \qquad
    \omega(\sigma)\to0
    \quad\mbox{as }\sigma\to0,
\end{equation}
for some $\delta>0$. Hence, for every fixed $k$,
\begin{equation}
    \int_0^T\int_G
    \left|
    \overline{T_k(\xi)G_0}
    -
    \overline{T_k(\xi)}\,\overline{G_0}
    \right|
\dx\dt
    \leq Ck\,\omega(\sigma).
\end{equation}
Thus, for each fixed $k$, this contribution vanishes as $\sigma\to0$. The
limit $k\to\infty$ is taken afterwards.

\subsection*{Step II: Compactness of $G_1$}

For fixed $\sigma>0$, define
\begin{equation}
    A^n_\sigma
    :=
    (-\Delta_H)^{-1}
    \big(
    \int_0^1
    (\partial_z^2\mathbbm{1}_\sigma)
    (\div_Hv^n-(\xi^n)^\gamma)\,dz
    \big).
\end{equation}
The uniform bounds imply that, for some $p>1$,
$A^n_\sigma$ is bounded in 
    $L^p(0,T;W^2_p(G))$,
whereas the renormalized continuity equation yields that 
$\partial_tT_k(\xi^n)$ is bounded in 
    $L^p(0,T;W^{-1}_p(G))$
after decreasing $p>1$, if necessary.

\begin{lem}[Div-Curl type convergence]
For every $\phi\in C^\infty_0(\mathbb T^2\times(0,T))$,
\begin{equation}
    \int_0^T\int_{\mathbb T^2}
    A^n_\sigma T_k(\xi^n)\phi\dx\dt
    \longrightarrow
    \int_0^T\int_{\mathbb T^2}
    \overline{A_\sigma}\,
    \overline{T_k(\xi)}\,
    \phi\dx\dt .
\end{equation}
\end{lem}

\begin{proof}
The spatial regularity of $A^n_\sigma$ combined with bounds for  $\partial_tT_k(\xi^n)$ in Sobolev spaces of negative order provides  the compensated compactness required for the product. Equivalently, one may first use compactness of the elliptic operator in the horizontal variables and then the time regularity furnished by the renormalized continuity equation. Therefore, the product has no oscillation defect.
\end{proof}

The above Lemma implies 
\begin{equation}
    \overline{T_k(\xi)G_1}
    =
    \overline{T_k(\xi)}\,\overline{G_1}.
\end{equation}
Thus,  $G_1$ produces no contribution to the effective-flux defect.

\subsection*{Step III: Analysis of $G_2$}

The term $G_2$ contains the transport structure and presents a  main difficulty  of our 
analysis. The continuity equation yields 
\begin{equation}
\begin{aligned}    
    G_2 &=
    -(-\Delta_H)^{-1}\div_H
    \int_0^1
    \bigl(\xi\partial_tv+\xi u\cdot\nabla v\bigr)
    \mathbbm{1}_\sigma\dz
\\
    &=
    -(-\Delta_H)^{-1}\div_H
    \int_0^1
    \bigl(
    \partial_t(\xi v)+\div(\xi u\otimes v)
    \bigr)
    \mathbbm{1}_\sigma\dz
    \equiv G_{21}+G_{22}.
\end{aligned}
\end{equation} 

\noindent
{\em Step III.a} We start with analyzing the first term of $G_2$ and remove first the vertical cut-off from the time derivative.

\begin{lem}
There exists $\alpha>0$ such that
\begin{equation}
    \big\|
    \int_0^1v(\mathbbm{1}_\sigma-1)\dz
    \big\|_{L^2(0,T;L^6(G))}
    \leq
    C\sigma^\alpha
    \|v\|_{L^2(0,T;H^1(\Omega))} \quad \mbox{ for all } \sigma >0. 
\end{equation}
\end{lem}

\begin{proof}
The difference $\mathbbm{1}_\sigma-1$ is supported in boundary layers whose thickness is of order $\sigma$. The estimate claimed 
follows from the vertical Sobolev regularity and the horizontal Sobolev embedding. 
\end{proof}

Writing
\begin{equation}
    \partial_t
    \big(
    \xi\int_0^1v\mathbbm{1}_\sigma\dz
    \big)
    =
    \partial_t(\xi\un v)
    +
    \partial_t
    \big(
    \xi\int_0^1v(\mathbbm{1}_\sigma-1)\dz
    \big),
\end{equation}
we aim  to estimate the second term. The truncation satisfies
\begin{equation}
    \partial_tT_k(\xi)
    +
    \div_H(T_k(\xi)\un v)
    +
    \bigl(\xi T_k'(\xi)-T_k(\xi)\bigr)
    \div_H\un v=0.
\end{equation}

Hence, 
\begin{equation}\begin{aligned}
\int_0^T\int_G
(-\Delta_H)^{-1}&\div_H
\big(
\xi\int_0^1v(\mathbbm{1}_\sigma-1)\dz
\big)
\partial_t(T_k(\xi)\phi)\dx\dt
\\
&=
-\int_0^T\int_G
(-\Delta_H)^{-1}\div_H
\big(
\xi\int_0^1v(\mathbbm{1}_\sigma-1)\dz
\big)
\left[
\partial_tT_k(\xi)\,\phi
+
T_k(\xi)\partial_t\phi
\right]
\dx\dt.
\end{aligned}\end{equation}
The term containing $\partial_t\phi$ is controlled immediately. For the remaining term,  we use the renormalized equation and write
\begin{equation}\begin{aligned}
&-\int_0^T\int_G
(-\Delta_H)^{-1}\div_H
\big(
\xi\int_0^1v(\mathbbm{1}_\sigma-1)\,\dz
\big)
\partial_tT_k(\xi)\,\phi\dx\dt
\\
&=
\int_0^T\int_G
(-\Delta_H)^{-1}\div_H
\big(
\xi\int_0^1v(\mathbbm{1}_\sigma-1)\dz
\big)
\left[
\div_H(T_k(\xi)\un v)
+
(\xi T_k'(\xi)-T_k(\xi))\div_H\un v
\right]\phi\dx\dt
=:I_1+I_2.
\end{aligned}
\end{equation}
For $I_1$ we obtain
\begin{equation}
    |I_1|
    \leq
    C
    \|\xi\|_{L^\infty(0,T;L^\gamma)}
    \big\|
    \int_0^1v(\mathbbm{1}_\sigma-1)\,dz
    \big\|_{L^2(0,T;L^6)}
    \|T_k(\xi)\|_{L^\infty}
    \|\un v\|_{L^2(0,T;L^{\infty-\theta}(G))}
    \leq Ck\sigma^\alpha .
\end{equation}
Note that  we adopted here the convention that $\infty-\theta$ denotes an arbitrarily large but finite number. Consistently, $p+\theta$ denotes a number arbitrarily close to $p$, but strictly larger than $p$.

For the second term we use the two-dimensional mapping properties of
$(-\Delta_H)^{-1}\div_H$ to obtain 
\begin{equation}\begin{aligned}
    |I_2|
    &\leq
    Ck
    \big\|
    (-\Delta_H)^{-1}\div_H
    \big(
    \xi\int_0^1v(\mathbbm{1}_\sigma-1)\dz
    \big)
    \big\|_{L^2(0,T;L^2(G))}
\leq
    Ck
    \big\|
    \xi\int_0^1v(\mathbbm{1}_\sigma-1)\dz
    \big\|_{L^2(0,T;L^1(G))}
\\
    &\leq
    Ck
    \|\xi\|_{L^\infty(0,T;L^2(G))}
    \|v\|_{L^2(0,T;L^2(G;L^\infty(0,1)))}
    \|\mathbbm{1}_\sigma-1\|_{L^1(0,1)}
    \leq Ck\sigma^\alpha.
\end{aligned}\end{equation}
Therefore, 
$G_{21}
    =
    (-\Delta_H)^{-1}\div_H
    \partial_t(\xi\un v)
    +
    R_{21}^{\sigma}$,
where, when paired with $T_k(\xi)$,
\begin{equation}
    |\langle R_{21}^{\sigma},T_k(\xi)\rangle|
    \leq Ck\sigma^\alpha.
\end{equation}

\noindent
{\em Step III.b Analysis of $G_{22}$}

The spatial transport term is decomposed as
\begin{equation}
    G_{22}
    =
    (-\Delta_H)^{-1}\div_H
    \int_0^1
    \div_H(\xi v\otimes v)\mathbbm{1}_\sigma\dz
    +
    (-\Delta_H)^{-1}\div_H
    \int_0^1
    \partial_z(\xi wv)\mathbbm{1}_\sigma\dz
    \equiv G_{221}+G_{222}.
\end{equation}
For $G_{222}$, integration by parts in $z$ gives
\begin{equation}
    G_{222}
    =
    -
    (-\Delta_H)^{-1}\div_H
    \int_0^1
    (\xi wv)\partial_z\mathbbm{1}_\sigma\dz.
\end{equation}
Noting that  $\xi w =
    -\div_H
    \left(
    \xi\int_0^z\widetilde v\dz'
    \right)$,
we obtain
\begin{multline}\label{eq:G222-decomp}
    G_{222}
    =
    (-\Delta_H)^{-1}\div_H
    \int_0^1
    \div_H
    \big(
    \int_0^z\xi\widetilde v\,dz'\otimes v
    \big)
    \partial_z\mathbbm{1}_\sigma\dz
-
    (-\Delta_H)^{-1}\div_H
    \int_0^1
    \big(
    \int_0^z\xi\widetilde v\dz'
    \big)
    \nabla_Hv\,
    \partial_z\mathbbm{1}_\sigma\dz .
\end{multline}

\begin{lem}[Estimates for $G_{222}$]
There exist $C>0,\alpha>0$ such that both terms in
\eqref{eq:G222-decomp} tend to zero as $\sigma\to0$. In addition, their contributions to the effective-flux defect is bounded by $C\sigma^\alpha$.
\end{lem}

\begin{proof}
For the first term, using the fact that $\xi$ is independent of $z$, we obtain
\begin{multline}\label{s3a}
    \big\|
    (-\Delta_H)^{-1}\div_H
    \int_0^1
    \div_H
    \big(
    \int_0^z\xi\widetilde v\,dz'\otimes v
    \big)
    \partial_z\mathbbm{1}_\sigma\dz
    \big\|_{L^1_tL^{1+\delta}_x}
\leq
    C\|\xi\|_{L^\infty_tL^\gamma_x}
    \big\|
    \int_0^1
    \big(
    \int_0^z\widetilde v\,dz'\otimes v
    \big)
    \partial_z\mathbbm{1}_\sigma\dz
    \big\|_{L^1_tL^{2-\delta}_x}.
\end{multline}
Since $\int_0^1\widetilde v\dz=0$,
we may write
$\int_0^z\widetilde v\dz'   =
    -\int_z^1\widetilde v\dz'$.
Moreover, $\partial_z\mathbbm{1}_\sigma$ is supported in the two boundary layers. Hence, 
\begin{multline}
    \int_0^1
    \big(
    \int_0^z\widetilde v\,dz'\otimes v
    \big)
    \partial_z\mathbbm{1}_\sigma\dz
=
    \int_0^\sigma
    \big(
    \frac1z\int_0^z\widetilde v\dz'\otimes v
    \big)
    z\partial_z\mathbbm{1}_\sigma\dz
    -
    \int_{1-\sigma}^1
    \big(
    \frac1{1-z}\int_z^1\widetilde v\dz'\otimes v
    \big)
    (1-z)\partial_z\mathbbm{1}_\sigma\dz .
\end{multline}
Consequently,
\begin{multline}
    \big\|
    \int_0^1
    \big(
    \int_0^z\widetilde v\dz'\otimes v
    \big)
    \partial_z\mathbbm{1}_\sigma\dz
    \big\|_{L^1_tL^{2-\delta}_x}
    \\
\leq
    C\left\|
    \|\widetilde v\|_{L^\infty_z}
    \|v\|_{L^\infty_z}
    \right\|_{L^1_tL^{2-\delta}_x}
    \frac1\sigma
    \big(
    \int_0^\sigma z\dz
    +
    \int_{1-\sigma}^1(1-z)\dz
    \big)
    \leq
    C
    \|v\|_{L^2_tL^{4-\delta}_xL^\infty_z}^2
    \sigma.
\end{multline}
The required anisotropic embedding follows from
\begin{equation}
    v\in L^2(0,T;H^1(\Omega))
    \hookrightarrow
    L^2
    \bigl(
    0,T;
    H^{1/2-\vartheta}(G);
    H^{1/2+\vartheta}(0,1)
    \bigr)
    \hookrightarrow
    L^2(0,T;L^{4-\vartheta}(G);L^\infty(0,1))
\end{equation}
for sufficiently small $\vartheta>0$. This proves \eqref{s3a}.
For the second term in \eqref{eq:G222-decomp}, we use the fact that 
$\nabla_Hv\in L^2$,
$\xi\in L^\infty(0,T;L^\gamma(G))$,
combined  with
$v,\widetilde v
\in
L^2(0,T;L^{\infty-\vartheta}(G);L^{2+\vartheta}(0,1))$.
Thanks to the improvement of the regularity via Sobolev embedding in $\T^2$ it is enough to control its the $L^{1+\delta}$ norm.
This gives, for some $\alpha>0$,
\begin{equation}
    \big\|
    \xi
    \int_0^1
    \big(
    \int_0^z\widetilde v\dz'
    \big)
    \nabla_Hv\,
    \partial_z\mathbbm{1}_\sigma\dz
    \big\|_{L^1(0,T;L^{1+\delta}(G))}
    \leq C\sigma^\alpha .
\end{equation}
To see the gain from the boundary layer explicitly, consider first  the lower boundary. Up to a change of the positive exponent,
\begin{equation}\begin{aligned}
    \int_0^\sigma
    \big|
    \int_0^z\widetilde v\dz'
    \big|
    |\nabla_Hv|\,
    |\partial_z\mathbbm{1}_\sigma|\dz
&\leq
    \big(
    \int_0^1|\widetilde v|^{2+\vartheta}\dz
    \big)^{1/(2+\vartheta)}
    \big(
    \int_0^1|\nabla_Hv|^2\dz
    \big)^{1/2}
    \big(
    \int_0^\sigma
    \frac{z^{1+\vartheta}}{\sigma^2}\dz
    \big)^{1/2}
\\
    &\leq
    C\sigma^\alpha
    \big(
    \int_0^1|\widetilde v|^{2+\vartheta}\dz
    \big)^{1/(2+\vartheta)}
    \big(
    \int_0^1|\nabla_Hv|^2\dz
    \big)^{1/2}.
\end{aligned}\end{equation}
The upper boundary is treated in the same way. We therefore conclude that
\begin{equation}
    \|G_{222}\|_{L^1((0,T)\times G)}
    \leq
    C
    \|\xi\|_{L^\infty(0,T;L^{2+\vartheta})}
    \|\widetilde v\|_{L^2_tL^{\infty-\vartheta}_xL^{2+\vartheta}_z}
    \|\nabla v\|_{L^2}
    \sigma^\alpha.
\end{equation}
Thus $G_{222}$ produces only a vanishing boundary-layer error.
\end{proof}

\subsection*{Step IV} 
We subdivide this step into the following two substeps. 

\vspace{.1cm}\noindent
{\em Step IV.a The crucial term $G_{221}$}

\noindent
This term arises from the particular structure of the primitive equations.   The
term $G_{221}$ contains the horizontal transport and, after averaging in $z$,
splits naturally into a purely two-dimensional contribution and a term
produced by the vertical fluctuations.
Note first that 
\begin{equation}
    (-\Delta_H)^{-1}\div_H
    \int_0^1
    \div_H(\xi v\otimes v)
    \mathbbm{1}_\sigma\dz
    =
    (-\Delta_H)^{-1}\div_H
    \int_0^1
    \div_H(\xi v\otimes v)\dz
    +R^\sigma,
\end{equation}
where
$R^\sigma\to0$
in a suitable $L^{1+\alpha}$ space. Indeed,
$\xi|v|^2
\in
L^\infty_tL^1_{x,z}
\cap
L^1_tL^{6/5}_{x,z}$,
which  gives the desired bound. 

Since $v=\un v+\widetilde v$,
$\int_0^1\widetilde v\dz=0$,
and $\xi$ is independent of $z$, we have
\begin{multline}
    (-\Delta_H)^{-1}\div_H
    \int_0^1
    \div_H(\xi v\otimes v)\dz
=
    (-\Delta_H)^{-1}
    \div_H\div_H(\xi\un v\otimes\un v)
    +
    (-\Delta_H)^{-1}\div_H\div_H
    \big(
    \xi\int_0^1
    \widetilde v\otimes\widetilde v\dz
    \big).
\end{multline}
The first term above is the classical two-dimensional convective contribution. Its
effective-flux defect vanishes by the argument based on the continuity
equation. The second term is specific to the primitive system and requires a
different mechanism.

Observe first that the products are well defined. Indeed, 
$\xi|v|^2\in
    L^{1+\alpha}_tL^{1+\alpha}_{x,z}$
for some $\alpha>0$, and
\begin{equation}
    \xi\int_0^1|v|^2\dz
    \in
    L^1_tL^{\infty}_x
    \cap
    L^\infty_tL^1_x
    \subset
    L^{1+\alpha}_tL^{2-\alpha}_x .
\end{equation}
Let us focus now on the fluctuation term. The effective-flux identity leads us to
\begin{equation}\begin{aligned}
T_k(\xi)\div_H\un v = & \,T_k(\xi)\xi^\gamma
+
T_k(\xi)
\big[
-
(-\Delta_H)^{-1}
\div_H\div_H
\big(
\xi\int_0^1
\widetilde v\otimes\widetilde v\dz
\big)
\big]
\\ 
&+ T_k(\xi)
\big[
-
(-\Delta_H)^{-1}\div_H
\big(
\xi\partial_t\un v
+
\xi\un v\cdot\nabla_H\un v
\big)
\big]
+
c(\sigma,k),
\end{aligned}\end{equation}
where $c(\sigma,k)\longrightarrow0$ in $L^1$ for fixed $k$ as $\sigma\to0$.

We regularize the fluctuation velocity in the horizontal variables and in time. In fact, set
\begin{equation}\label{U-mol}
    U^n:=\widetilde v^n_\sigma
    =
    \pi_\sigma\ast_{t,x}\widetilde v^n
    \mbox{ and }
    U:=\widetilde v_\sigma
    =
    \pi_\sigma\ast_{t,x}\widetilde v.
\end{equation}
For fixed $\sigma>0$, the regularized sequence possesses sufficient compactness in $(t,x)$.
We decompose the second term in brackets above as  
\begin{equation}\label{eq:s22}\begin{aligned}
   & T_k(\xi)
    \big[
    -
    (-\Delta_H)^{-1}\div_H\div_H
    \big(
    \xi\int_0^1
    \widetilde v\otimes\widetilde v\dz
    \big)
    \big] \\
&= \xi
    \big[
    -
    (-\Delta_H)^{-1}\div_H\div_H
    \big(
    \xi\int_0^1
    \widetilde v_\sigma\otimes\widetilde v_\sigma\dz
    \big)
    \big]
+ (T_k(\xi)-\xi)
    \big[
    -
    (-\Delta_H)^{-1}\div_H\div_H
    \big(
    \xi\int_0^1
    \widetilde v_\sigma\otimes\widetilde v_\sigma\dz
    \big)
    \big] \\
\qquad &+ 
    T_k(\xi)
    \big[
    -
    (-\Delta_H)^{-1}\div_H\div_H
    \big(
    \xi\int_0^1
    \big(
    \widetilde v\otimes\widetilde v
    -
    \widetilde v_\sigma\otimes\widetilde v_\sigma
    \big)\dz
    \big)
    \big]
 =:J_1+J_2+J_3.
\end{aligned}
\end{equation}

The term $J_1$ contains the main mechanism. Let
\begin{equation}
    \Delta_H\phi^n=\xi^n-h^n
    \mbox{ on }\mathbb T^2,
\end{equation}
where $h^n$ is the spatial mean of $\xi^n$, and similarly
    $\Delta_H\phi=\xi-h$.
To simplify the notation we temporarily suppress the index $n$ and consider the principal
part of $J_1$. Terms involving the constants $h^n$ are lower order and compact. 
Therefore, the only possible defect is generated by
\begin{equation}
    \Delta_H\phi
    \big[
    -
    (-\Delta_H)^{-1}\div_H\div_H
    \big(
    \Delta_H\phi
    \int_0^1U\otimes U\dz
    \big)
    \big].
\end{equation}

The algebraic structure becomes transparent if one first freezes $z$ and regards $U$ as smooth. Up to terms in which a derivative falls on $U$, we have
\begin{equation}\begin{aligned}
\int_G
&\Delta_H\phi
\left[
-
(-\Delta_H)^{-1}
\div_H\div_H(\Delta_H\phi\,U\otimes U)
\right]\dx
\cong
\int_G
\Delta_H\phi
\left[
-
(-\Delta_H)^{-1}
\div_H\div_H\bigl(\Delta_H(\phi U\otimes U)\bigr)
\right]\dx
\\
&\cong
\int_G
\Delta_H\phi\,
\div_H\div_H(\phi U\otimes U)\dx
=
\int_G
\partial_k\partial_k\phi\,
\partial_l\partial_m(\phi U^lU^m)\dx
\\
&\cong
-\int_G
U^m\partial_m\partial_k\partial_k\phi\,
(U^l\partial_l\phi)\dx
\cong
\int_G
\partial_k(U\cdot\nabla_H\phi)\,
\partial_k(U\cdot\nabla_H\phi)\dx
\\
&=
\int_G
|\nabla_H(U\cdot\nabla_H\phi)|^2\dx
\geq0.
\end{aligned}\end{equation}
Here $\cong$ means equality modulo terms containing derivatives of $U$ and at most first horizontal derivatives of $\phi$.

After integration in $z$, the above identity takes the form
\begin{multline}
\int_G
\Delta_H\phi
\big[
-
(-\Delta_H)^{-1}
\div_H\div_H
\big(
\Delta_H\phi
\int_0^1U\otimes U\dz
\bigl)
\big]\dx
=
\int_G\int_0^1
|\nabla_H(U\cdot\nabla_H\phi)|^2\dz\dx
+
\sum_l{\rm Comp}_l .
\end{multline}
The terms ${\rm Comp}_l$ contain at least one derivative of the regularised velocity. Their typical form is
\begin{equation}
    \Delta_H\phi
    \left[
    -
    (-\Delta_H)^{-1}
    \div_H\div_H
    \bigl(
    \nabla_H\phi\,\nabla_HU\otimes U
    \bigr)
    \right].
\end{equation}

For fixed $\sigma$, the field $U^n$ is smooth in $(t,x)$ and converges strongly in the corresponding local spaces. Moreover,
$\nabla_H\phi^n  \in
    L^\infty(0,T;W^1_\gamma(G))$
and its time derivative is controlled in a Sobolev space of negativew order through the continuity equation. Consequently, all the terms ${\rm Comp}_l$ are compact. Thus
\begin{equation}
\overline{
\Delta_H\phi
\left[
-
(-\Delta_H)^{-1}
\div_H\div_H
\bigl(
\nabla_H\phi\,\nabla_HU\otimes U
\bigr)
\right]
}
=
\Delta_H\phi
\left[
-
(-\Delta_H)^{-1}
\div_H\div_H
\bigl(
\nabla_H\phi\,\nabla_HU\otimes U
\bigr)
\right].
\end{equation}
Hence,  these terms cancel when the weak limit is compared with the expression evaluated at the weak limits.
We therefore obtain the fundamental relation
\begin{equation}
\begin{aligned}
&\overline{
\Delta_H\phi
\big[
-
(-\Delta_H)^{-1}
\div_H\div_H
\big(
\Delta_H\phi
\int_0^1U\otimes U\dz
\big)
\big]
}
-
\Delta_H\phi
\big[
-
(-\Delta_H)^{-1}
\div_H\div_H
\big(
\Delta_H\phi
\int_0^1U\otimes U\dz
\big)
\big]
\\
&=
\int_0^1
\left(
\overline{
|\nabla_H(U\cdot\nabla_H\phi)|^2
}
-
|\nabla_H(U\cdot\nabla_H\phi)|^2
\right)\dz
\geq0 .
\end{aligned}
\end{equation}
Let us emphasize that the contribution generated by the vertical fluctuations need
not to vanish. The essential observation here  is that its defect is non-negative.

\smallskip\noindent
{\em Step IV.b The remainder terms}

It remains to show that $J_2$ and $J_3$ are negligible.

\begin{lem}
The second term in \eqref{eq:s22} satisfies
\begin{equation}\label{Lem45}
    \big\|
    (T_k(\xi)-\xi)
    \big[
    -
    (-\Delta_H)^{-1}
    \div_H\div_H
    \big(
    \xi\int_0^1
    \widetilde v_\sigma\otimes\widetilde v_\sigma\dz
    \big)
    \big]
    \big\|_{L^1}
    \leq Ck^{-\alpha}
\end{equation}
for some $C,\alpha>0$.
\end{lem}

\begin{proof}
Choose $\alpha>0$ sufficiently small so that $2+\alpha<\gamma$. H\"older's inequality and the horizontal Sobolev embedding yield that the 
left hand side of \eqref{Lem45} is bounded by  
\begin{equation}
    C
    \|T_k(\xi)-\xi\|_{L^\infty(0,T;L^{2+\alpha}(G))}
    \big\|
    \xi\int_0^1|v|^2\dz
    \big\|_{L^1(0,T;L^{2-\alpha}(G))}.
\end{equation}
The second factor above is uniformly bounded, whereas the first one tends to zero with a power of $k$ by Chebyshev's inequality and the facr that $\xi\in L^\infty(0,T;L^\gamma(G))$. Hence, we proved that the left hand side \eqref{Lem45} is bounded by 
 $\leq Ck^{-\alpha}$, 
after a possible decrease of  $\alpha>0$.
\end{proof}

The treatment of $J_3$ requires the weighted compactness estimate proved in Appendix~\ref{sec:weighted-compactness}. In particular, Lemma~\ref{lem:J3} and Corollary~\ref{cor:J3} provide the required compactness of the fluctuation field.
Using Lemma~\ref{lem:J3}, we estimate $J_3$. Since $\gamma>2$, we have
$\gamma+1>3$, and hence we may choose $\alpha>0$ so small that
$3+\alpha<\gamma+1$.
Then
\begin{equation}\begin{aligned}
    \big\|
    &T_k(\xi)
    \big[
    -
    (-\Delta_H)^{-1}
    \div_H\div_H
    \left(
    \xi\int_0^1
    \big(
    \widetilde v\otimes\widetilde v
    -
    \widetilde v_\sigma\otimes\widetilde v_\sigma
    \big)\dz
    \right)
    \big]
    \big\|_{L^1}
\\
    &\leq
    C
    \|\xi\|_{L^{\gamma+1}}
    \big\|
    \xi\int_0^1
    (\widetilde v-\widetilde v_\sigma)
    \otimes
    (\widetilde v,\widetilde v_\sigma)\dz
    \big\|_{L^{3/2-\alpha}}
\\
    &\leq
    C\|\xi\|_{L^{\gamma+1}}
    \big[
    \delta^{-1}
    \big\|
    \xi\int_0^1
    |\widetilde v-\widetilde v_\sigma|^2\dz
    \big\|_{L^{3/2-\alpha}}
    +
    \delta
    \big\|
    \xi\int_0^1
    (|\widetilde v|+|\widetilde v_\sigma|)^2\dz
    \big\|_{L^{3/2-\alpha}}
    \big].
\end{aligned}\end{equation}
The required integrability follows from
\begin{equation}
    \xi\int_0^1|v|^2\dz
    \in
    L^\infty(0,T;L^1(G))
    \cap
    L^1(0,T;L^{2+\alpha}(G)).
\end{equation}
Indeed, complex interpolation gives
\begin{equation}
    \left(
    L^\infty(0,T;L^1(G));
    L^1(0,T;L^{2+\alpha}(G))
    \right)_s
    =
    L^{\frac32+\eta}((0,T)\times G)
\end{equation}
for suitable $s\in(0,1)$ and some $\eta>0$. Interpolating once more with $L^1$ and using Lemma~\ref{lem:J3}, we obtain
\begin{equation}
    \big\|
    \xi\int_0^1
    |\widetilde v-\widetilde v_\sigma|^2\dz
    \big\|_{L^{3/2-\alpha}}
    \leq
    C\omega(\sigma)^\alpha .
\end{equation}
Choosing first $\delta=\delta(\sigma)$ and then the mollification parameters appropriately, we conclude that
\begin{equation}
    \|J_3\|_{L^1}
    \leq C\omega(\sigma)^\alpha
    \longrightarrow0.
\end{equation}
In what follows, $\alpha>0$ denotes a generic sufficiently small exponent whose value may change from line to line.

Finally, consider the purely two-dimensional contribution
\begin{equation}\label{2dterm}
    (-\Delta_H)^{-1}\div_H
    \left(
    \partial_t(\xi\un v)
    +
    \div_H(\xi\un v\otimes\un v)
    \right).
\end{equation}
This term does not vanish identically. However, its contribution to the effective-flux defect vanishes by the classical effective-viscous-flux argument, using
\begin{equation}
    \partial_t\xi+\div_H(\xi\un v)=0.
\end{equation}
For a detailed  analysis of  (\ref{2dterm}) we refer to Section \ref{sec:epsilon-limit}.
Thus, the only non-trivial defect remaining from $G_2$ is the non-negative fluctuation term identified above.

\subsection*{Step V: Conclusion}

Subtracting the renormalized continuity equation for the limit from the weak limit of the renormalized equations gives
\begin{multline}
    \partial_t
    \bigl(
    \overline{L_k(\xi)}-L_k(\xi)
    \bigr)
    +
    \div_H
    \left(
    (\overline{L_k(\xi)}-L_k(\xi))\un v
    \right)
    +
    \overline{T_k(\xi)\div_H\un v}
    -
    \overline{T_k(\xi)}\div_H\un v
    =
    \bigl(
    T_k(\xi)-\overline{T_k(\xi)}
    \bigr)
    \div_H\un v .
\end{multline}
Using \eqref{eq:decomposition}, the analysis of $G_0,G_1,G_2$, and then letting $\sigma\to0$ for fixed $k$, we arrive at
\begin{equation}\begin{aligned}
    \frac{d}{dt}
    \int_G
    \bigl(
    \overline{L_k(\xi)}-L_k(\xi)
    \bigr)\dx
&    +
    \int_G
    \left(
    \overline{T_k(\xi)\xi^\gamma}
    -
    \overline{T_k(\xi)}\,
    \overline{\xi^\gamma}
    \right)\dx \\
& +
    \int_G\int_0^1
    \left(
    \overline{
    |\nabla_H(U\cdot\nabla_H\phi)|^2
    }
    -
    |\nabla_H(U\cdot\nabla_H\phi)|^2
    \right)
    \dz\dx 
    \leq r_k,
\end{aligned}\end{equation}
where $r_k\to0$ as $k\to\infty$.
Note that both defect terms on the left-hand side are non-negative. For the fluctuation term this follows from the weak lower semicontinuity established in Step IV. For the pressure term, let $\nu_{t,x}$ denote the Young measure generated by $\xi^n$. Then
\[
\overline{T_k(\xi)}
=
\langle\nu_{t,x},T_k\rangle,
\quad
\overline{\xi^\gamma}
=
\langle\nu_{t,x},z^\gamma\rangle
\quad \mbox{ and } \quad
\overline{T_k(\xi)\xi^\gamma}
=
\langle\nu_{t,x},T_k(z)z^\gamma\rangle .
\]
Therefore, 

\begin{equation}\begin{aligned}
\overline{T_k(\xi)\xi^\gamma}-\overline{T_k(\xi)}\,\overline{\xi^\gamma} &=
\langle\nu_{t,x},T_k(z)z^\gamma\rangle - \langle\nu_{t,x},T_k(z)\rangle \langle\nu_{t,x},z^\gamma\rangle \\
&=
\frac12
\int_0^\infty\int_0^\infty
\bigl(T_k(z)-T_k(y)\bigr)
\bigl(z^\gamma-y^\gamma\bigr)
\,d\nu_{t,x}(z)\,d\nu_{t,x}(y)
\geq0,
\end{aligned}\end{equation}
since  both $T_k$ and $z\mapsto z^\gamma$ are non-decreasing on $[0,\infty)$.
It follows that
\begin{equation}
    \sup_{t\in[0,T]}
    \int_G
    \bigl(
    \overline{L_k(\xi)}-L_k(\xi)
    \bigr)(t)\dx
    \leq r_k.
\end{equation}
Letting $k\to\infty$ and recalling that
$L_k(\xi)\longrightarrow L(\xi)=\xi\ln\xi$
in the usual truncation procedure, we obtain
\begin{equation}
    \overline{L(\xi)}-L(\xi)=0.
\end{equation}
Since $L(\xi)=\xi\ln\xi$ is strictly convex on $(0,\infty)$, the Young measure associated with $\{\xi^n\}$ coincides with  a Dirac mass almost everywhere. Consequently,
$\xi^n\to\xi \mbox{ a.e. in }(0,T)\times G$.
Combining this  with the uniform $L^{\gamma+1}$ bound yields 
\begin{equation}
    \xi^n\to\xi
    \quad\mbox{strongly in }L^q((0,T)\times G)
\end{equation}
for every
$1\leq q<\gamma+1$.
In particular, since $\gamma>2$,
$\xi^n\to\xi \mbox{ strongly in }L^3((0,T)\times G)$.

It remains to prove strong convergence of the momentum, namely
\begin{equation}
    \xi^nv^n\to\xi v
    \quad\mbox{strongly in }L^1((0,T)\times\Omega).
\end{equation}
Besides the strong convergence of $\xi^n$, we know that $v^n\rightharpoonup v
\mbox{ in }L^2(0,T;H^1(\Omega))$.
Moreover, the momentum equation provides, for some $p>1$ and some fixed integer $m\geq1$ that 
\begin{equation}\label{eq:mom-neg}
    \partial_t(\xi^nv^n)
    \quad\mbox{ is bounded in}\quad
    L^p(0,T;W^{-m}_{p}(\Omega)).
\end{equation}

The strong convergence of $\xi^n$ in $L^3$ implies the uniform translation estimate
\begin{equation}
    \sup_{|h|\leq h_0}
    \sup_n
    \|\xi^n(\cdot+h)-\xi^n(\cdot)\|_{L^3((0,T)\times G)}
    =
    \omega_\xi(h_0),
\end{equation}
where $\omega_\xi(h_0)\to0$ as $h_0\to0$.
Let $K_h$ be a non-negative normalized kernel of the form $K_h(z)
    \simeq
    \frac1{|\ln h|}
    \frac1{(|z|+h)^d}$,
localized in a fixed neighbourhood of the origin. Then $K_h\to\delta_0$ in the sense of distributions. Then 
\bea
    \int_0^T\int_\Omega\int
    &K_h(z)
    |
    \xi^n(x+z)v^n(x+z)
    -
    \xi^n(x)v^n(x)
    |
    \dz\dx\dt \\
  &  \leq
    \int_0^T\int_\Omega\int
    K_h(z)
    |\xi^n(x+z)-\xi^n(x)|
    |v^n(x+z)|
    \dz\dx\dt \\
& \qquad +
    \int_0^T\int_\Omega\int
    K_h(z)
    |\xi^n(x)|
    |v^n(x+z)-v^n(x)|
    \dz\dx\dt .
\eea
For the first term, we see that 
\bea
    \int_0^T\int_\Omega\int
   & K_h(z)
    |\xi^n(x+z)-\xi^n(x)|
    |v^n(x+z)|
    \dz\dx\dt
\\
 &   \leq
    \big(
    \int_0^T\int_\Omega\int
    K_h(z)
    |\xi^n(x+z)-\xi^n(x)|^2
    \dz\dx\dt
    \big)^{1/2} \big(
    \int_0^T\int_\Omega\int
    K_h(z)|v^n(x+z)|^2
    \dz\dx\dt
    \big)^{1/2}
\\
  &  \leq
    C\omega_\xi(h)\|v^n\|_{L^2}
    \longrightarrow0
    \quad\mbox{ as }h\to0,
\eea
uniformly in $n$. For the second term, the maximal function estimate
\begin{equation}
    |v^n(x+z)-v^n(x)|
    \leq
    C|z|
    \left(
    M|\nabla v^n|(x+z)+M|\nabla v^n|(x)
    \right)
\end{equation}
yields
\bea
    \int_0^T\int_\Omega\int
    &K_h(z)
    |\xi^n(x)|
    |v^n(x+z)-v^n(x)|
    \dz\dx\dt
\\
   & \leq
    C\|\xi^n\|_{L^2}
    \big(
    \int_0^T\int_\Omega\int
    K_h(z)|z|^2
    \left(
    M[|\nabla v^n|^2](x+z)
    +
    M[|\nabla v^n|^2](x)
    \right)
    \dz\dx\dt
    \big)^{1/2}
\\
  &  \leq
    C|\ln h|^{-1/2}.
\eea
Consequently,
\begin{equation}
    \sup_n
    \int_0^T\int_\Omega\int
    K_h(z)
    |
    \xi^n(x+z)v^n(x+z)
    -
    \xi^n(x)v^n(x)
    |
    \dz\dx\dt
    \longrightarrow0
    \mbox{ \ \ as $h\to0$.}
\end{equation}
For each fixed $h>0$, spatial convolution improves the regularity, while the bound on
$\partial_t(\xi^nv^n)$ gives time compactness. Hence, after extraction of a subsequence,
$K_h\ast(\xi^nv^n)
    \longrightarrow
    K_h\ast(\xi v)$
strongly in $L^1((0,T)\times\Omega)$.

Finally,
\begin{multline}
    \|\xi^nv^n-\xi^mv^m\|_{L^1}
    \leq
    \|\xi^nv^n-K_h\ast(\xi^nv^n)\|_{L^1} +
    \|\xi^mv^m-K_h\ast(\xi^mv^m)\|_{L^1}
    +
    \|K_h\ast(\xi^nv^n)-K_h\ast(\xi^mv^m)\|_{L^1}.
\end{multline}
The first two terms are uniformly small for $h$ sufficiently small, whereas for fixed $h$ the last term tends to zero as $n,m\to\infty$. Thus $\{\xi^nv^n\}$ is a Cauchy sequence in $L^1$, and therefore
\begin{equation}
    \xi^nv^n\to\xi v
    \qquad\mbox{strongly in }L^1((0,T)\times\Omega).
\end{equation}
The strong convergence of the density and momentum allows us to pass to the limit in the remaining nonlinear terms of the weak formulation. This completes the proof of Proposition 3.1.
\end{proof}

\section{Construction of approximate solutions}\label{sec:construction}

Throughout this section let $\varepsilon>0$ and $b>0$ be fixed. We set
\[
    p_b(\xi):=\xi^\gamma+b\xi^\Gamma,
    \qquad \Gamma>4,
\]
and put $b=0$ as $\gamma >4$.
All constants in this section may depend on $\varepsilon$ and $b$, but are
independent of the Galerkin dimension $N$. This is sufficient for the existence of approximate solutions at the present
stage, since the limits $\varepsilon\to0$ and $b\to0$ will be considered only
after the passage $N\to\infty$.

\subsection{Construction of approximate solutions}

We construct approximate solutions within the compactness framework of the
preceding section by taking into account  a Galerkin approximation for the horizontal velocity. 

For  $N\in\mathbb N$ we define
\begin{equation}
    v^N(t,x,z)
    :=
    \sum_{k=1}^N a_k^N(t)e_k(x,z),
    \label{eq:galerkin_velocity}
\end{equation}
where $\{e_k\}_{k\in\mathbb N}$ is a smooth basis of the energy space
associated with the boundary conditions for $v$. In particular, the basis
functions are periodic in the horizontal variables and satisfy the
homogeneous Dirichlet condition at $z=1$. We set
\begin{equation}
    V^N
    :=
    \operatorname{span}\{e_1,\ldots,e_N\}
    \subset H^1(\Omega).
    \label{eq:subspaces}
\end{equation}
The vertical average of $v^N$ is denoted by
\begin{equation}
    \un v^N(t,x)
    :=
    \int_0^1v^N(t,x,z)\dz
    =
    \sum_{k=1}^N
    a_k^N(t)
    \int_0^1e_k(x,z)\dz.
    \label{eq:zavg}
\end{equation}
For fixed $N$, all spatial norms on $V^N$ are equivalent and the velocity
field is smooth with respect to the spatial variables.

\subsection{Approximate density and coupled system}

Let $\xi^N$ denote the approximate density. It solves the regularized continuity equation
\begin{equation}
    \partial_t\xi^N
    +
    \div_H(\xi^N\un v^N)
    =
    \varepsilon\Delta_H\xi^N.
    \label{eq:density_approx}
\end{equation}
We now choose smooth initial data $\xi_0^N$ approximating $\xi_0$ and satisfying $\xi_0^N\geq c_N>0$.
For fixed $N$ and a given $v^N$, equation
\eqref{eq:density_approx} is a classical parabolic equation in $G$.
By the maximum principle, strict positivity of $\xi^N$ is preserved. 

The Galerkin momentum equation is written in conservative form as 
\bea
   & \int_\Omega
   \partial_t\big[(\xi^N+\varepsilon)v^N\big]
    \cdot\Phi^N\dx\dz
    +
    \int_\Omega
    \div\big(\xi^N u^N\otimes v^N\big)
    \cdot\Phi^N\dx\dz
\\
   & -
    \int_\Omega
    \big(
    \Delta v^N+\nabla_H\div_Hv^N
    \big)\cdot\Phi^N\,dxdz
    +
    \int_\Omega
    \nabla_Hp_b(\xi^N)\cdot\Phi^N\dx\dz
  +
    \varepsilon
    \int_\Omega
    \big(
    \nabla_H\xi^N\cdot\nabla_H
    \big)v^N\cdot\Phi^N\dx\dz
    =0
    \label{eq:momentum_approx}
\eea
for every $\Phi^N\in V^N$. Here we set $u^N=(v^N,w^N)$.
The additional term $\varepsilon v^N$ in the momentum is introduced at the
Galerkin level in order to keep the finite-dimensional mass matrix uniformly
positive.

The vertical velocity is reconstructed from the continuity equation. We set
\begin{equation}
    \xi^Nw^N(t,x,z)
    :=
    -\int_0^z
    \div_H
    \big(
    \xi^N(t,x)\widetilde v^N(t,x,z')
    \big)\dz',
    \label{eq:w_definition}
\end{equation}
where $\widetilde v^N=v^N-\un v^N$. Since $\int_0^1\widetilde v^N\dz=0$, we see that  $w^N=0$ at $z=0,1$. 
Moreover,
\eqref{eq:density_approx} combined  with \eqref{eq:w_definition} gives
\[
    \partial_t\xi^N
    +
    \div(\xi^Nu^N)
    =
    \varepsilon\Delta_H\xi^N.
\]

\subsection{Galerkin approximation and local solvability}

For fixed $N$, we now solve the coupled parabolic--finite-dimensional system by
a fixed point argument. Given
\[
    v_{\rm in}\in C([0,\tau];V^N),
\]
let $\xi[v_{\rm in}]$ denote the solution of
\eqref{eq:density_approx} with transport velocity $\un v_{\rm in}$.
We then solve the finite-dimensional momentum equation with this density
and denote the resulting velocity by $v_{\rm out}$. This defines a mapping
\[
    T:C([0,\tau];V^N)\longrightarrow C([0,\tau];V^N),
    \qquad
    T(v_{\rm in}):=v_{\rm out}.
\]
The finite-dimensional equation for the coefficients contains the mass
matrix $M_{ij}[\xi](t)
    :=
    \int_\Omega
    (\xi+\varepsilon)e_i\cdot e_j\,dx$.
Since $\xi\geq0$, we have 
$\sum_{i,j=1}^N
    M_{ij}[\xi]a_ia_j
    \geq
    \varepsilon
    \big\|
    \sum_{i=1}^Na_ie_i
    \big\|_{L^2(\Omega)}^2$,
and hence $M[\xi]$ is uniformly invertible for fixed $\varepsilon>0$.

The parabolic equation depends continuously on the prescribed velocity,
while the finite-dimensional momentum equation depends continuously on
the density. On a sufficiently short time interval $[0,\tau]$, the map
$T$ maps a bounded set of $C([0,\tau];V^N)$ into itself. The corresponding
coefficient functions are uniformly bounded and equicontinuous. Since
$V^N$ is finite dimensional, the Arzel\`a--Ascoli theorem gives compactness
of $T$. Hence the Schauder fixed point theorem yields a fixed point
$v^N=T(v^N)$,
and therefore a local solution $(\xi^N,v^N)$.

We next derive estimates that prevent finite-time breakdown and extend the
Galerkin solution to the whole interval $[0,T]$.
Testing \eqref{eq:momentum_approx} with $v^N$ and using
\eqref{eq:density_approx}, we obtain
\begin{multline}
    \frac{d}{dt}
    \int_\Omega
    \big[
    \frac12(\xi^N+\varepsilon)|v^N|^2
    +
    \frac{1}{\gamma-1}(\xi^N)^\gamma
    +
    \frac{b}{\Gamma-1}(\xi^N)^\Gamma
    \big]\dx\dz
    +
    \int_\Omega
    \left(
    |\nabla v^N|^2
    +
    |\div_Hv^N|^2
    \right)\dx\dz
\\
    +
    \varepsilon c_\gamma
    \int_G
    (\xi^N)^{\gamma-2}
    |\nabla_H\xi^N|^2\dx\dz
    +
    \varepsilon b c_\Gamma
    \int_G
    (\xi^N)^{\Gamma-2}
    |\nabla_H\xi^N|^2\dx\dz
    =0,
\end{multline}
where $c_\gamma,c_\Gamma>0$.
In particular,
\begin{equation}
    \sup_{t\in[0,T]}
    \int_\Omega
    \left[
    (\xi^N+\varepsilon)|v^N|^2
    +
    (\xi^N)^\gamma
    +
    b(\xi^N)^\Gamma
    \right]\dx \dz +\int_0^T
    \|v^N\|_{H^1(\Omega)}^2\dt
    \leq C.
\end{equation}

At this approximation level the exponent $\Gamma > 4$ is supplied by
the artificial pressure. In particular, since $\Gamma >4$,
$\xi^N\in L^\infty(0,T;L^4(G))$,
with a bound independent of $N$.

Testing \eqref{eq:density_approx} by $\xi^N$ gives
\begin{equation}
    \frac12\frac{d}{dt}
    \int_G(\xi^N)^2\,dx
    +
    \varepsilon
    \int_G|\nabla_H\xi^N|^2\,dx
    =
    -\frac12
    \int_G
    (\xi^N)^2
    \div_H\un v^N\,dx .
\end{equation}
Consequently,
\begin{equation}
    \frac12\frac{d}{dt}
    \|\xi^N\|_{L^2(G)}^2
    +
    \varepsilon
    \|\nabla_H\xi^N\|_{L^2(G)}^2
    \leq
    C
    \|\xi^N\|_{L^4(G)}^2
    \|\div_H\un v^N\|_{L^2(G)}.
\end{equation}
Thus, for fixed $\varepsilon$ and $b$,
\begin{equation}
    \xi^N
    \mbox{ is bounded in }     L^\infty(0,T;L^2(G))
    \cap
    L^2(0,T;H^1(G)).
\end{equation}

These estimates exclude blow-up of the Galerkin coefficients. By the
standard continuation criterion for finite-dimensional ODEs, the local
solution extends to $[0,T]$.

\subsection{Passage to the limit $N\to\infty$}

We keep $\varepsilon>0$ and $b>0$ fixed and pass to the limit
$N\to\infty$. The estimates above give, uniformly in $N$,
\begin{equation}
    \xi^N
    \in
    L^\infty(0,T;L^\Gamma(G))
    \cap
    L^2(0,T;H^1(G)),
    \quad \mbox{ and } \quad
    v^N
    \in
    L^\infty(0,T;L^2(\Omega))
    \cap
    L^2(0,T;H^1(\Omega)),
\end{equation}
where the $L^\infty_tL^2_x$ bound for $v^N$ may depend on $\varepsilon$.
The pressure dissipation also gives that 
\begin{equation}
    (\xi^N)^{\Gamma/2}
    \quad\mbox{is bounded in}\quad
    L^\infty(0,T;L^2(G))
    \cap
    L^2(0,T;H^1(G)),
\end{equation}
where the constant is allowed to depend on $b$.
Since the horizontal space is two-dimensional, we obtain  an integrability gain for the density.
Moreover, from \eqref{eq:density_approx},
\[
    \partial_t\xi^N
    =
    -\div_H(\xi^N\un v^N)
    +
    \varepsilon\Delta_H\xi^N,
\]
and therefore $\{\partial_t\xi^N\}$ is bounded in Sobolev space of suitable negative order. The Aubin--Lions lemma, followed by interpolation with the
higher integrability above, gives,  for some $\theta>0$,
\bea \label{N2}
&\xi^N \to \xi && \mbox{ strongly in } L^{\Gamma+\theta}(G\times(0,T)), \\
 &v^N\rightharpoonup v &&
       \mbox{ weakly-* in }
       L^\infty(0,T;L^2(\Omega))
       \mbox{ and weakly in }
       L^2(0,T;H^1(\Omega)).
       \eea
In particular,
\begin{equation}
    p_b(\xi^N)\to p_b(\xi)
    \quad
    \mbox{strongly in }L^{1+\theta}(G\times(0,T)),
\end{equation}
after decreasing $\theta>0$ if necessary.
The continuity equation therefore passes directly to the limit and we obtain 
\begin{equation}
    \partial_t\xi
    +
    \div_H(\xi\un v)
    =
    \varepsilon\Delta_H\xi.
\end{equation}

The momentum equation requires a particular  analysis.  We first establish compactness
of the regularised momentum. By the weak representation of the
vertical transport term and \eqref{eq:momentum_approx} we see that 
\begin{equation}\label{N3}
    \partial_t\big((\xi^N+\varepsilon)v^N\big)
    \quad\mbox{is uniformly bounded in}\quad
    L^{12/11}(0,T;W^{-3}_2(\Omega)).
\end{equation}
The exponent $12/11$ is not optimal here but is sufficient for our purposes. 

Let us explain  why \eqref{N3} holds. The viscous and pressure terms are
immediately controlled in a Sobolev space of negatice order. The convective terms
are controlled by the energy and Sobolev estimates. The only term requiring
additional information is
\[
    \varepsilon
    \nabla_H\xi^N\cdot\nabla_Hv^N .
\]
For fixed $\varepsilon>0$, standard parabolic regularity applied to
\eqref{eq:density_approx} gives, for a suitable exponent,
\begin{equation}
    \nabla_H\xi^N
    \in
    L^{12/5}((0,T)\times G).
\end{equation}
Indeed, using
$\un v^N\in L^4(0,T;L^4(G))$
and the two-dimensional bounds for $\xi^N$, we see that the transport term
$\xi^N\un v^N$ belongs to a space with exponent strictly larger than two.
Consequently,
\begin{equation}
    \nabla_H\xi^N\cdot\nabla_Hv^N
    \in
    L^{12/11}(0,T;W^{-2}_2(\Omega)).
\end{equation}
The precise value of the exponent is not important here. 
Combining \eqref{N3} with the spatial estimates for
$(\xi^N+\varepsilon)v^N$ and applying the Aubin--Lions lemma, we obtain
\begin{equation}\label{N4}
    (\xi^N+\varepsilon)v^N
    \to
    (\xi+\varepsilon)v
    \quad
    \mbox{ strongly in }
    L^2(\Omega\times(0,T)).
\end{equation}
These are the basic compactness properties which will be used later on. In particular, after
decreasing the exponent slightly if necessary,
\begin{equation}
    (\xi^N+\varepsilon)v^N
    \to
    (\xi+\varepsilon)v
    \quad
    \mbox{ strongly in }L^{2-\theta}(\Omega\times(0,T)).
\end{equation}

We next  consider the horizontal part of the convective term. By 
\eqref{N4} and the weak convergence of $v^N$, we see that 
\begin{equation}
    (\xi^N+\varepsilon)v^N\otimes v^N
    \rightharpoonup
    (\xi+\varepsilon)v\otimes v
    \quad
    \mbox{in }L^{1+\theta}(\Omega\times(0,T)),
\end{equation}
where we used the fact that 
\begin{equation}
    (\xi^N+\varepsilon)v^N\otimes v^N
    \in
    L^\infty(0,T;L^1(\Omega))
    \cap
    L^1(0,T;L^{6/5}(\Omega))
    \subset
    L^{1+\theta}(\Omega\times(0,T)).
\end{equation}
Hence, 
\begin{equation}
    \xi^Nv^N\otimes v^N
    \rightharpoonup
    (\xi+\varepsilon)v\otimes v
    -
    \varepsilon\overline{v\otimes v}
\quad \mbox{ and  equivalently } \quad 
    \xi^Nv^N\otimes v^N
    \rightharpoonup
    \xi v\otimes v
    +
    \varepsilon
    \left(
    v\otimes v-\overline{v\otimes v}
    \right).
\end{equation}

Note that the second term is indeed an $\varepsilon$-defect. Interpolating  between
$\sqrt{\varepsilon}\,v^N  \in L^\infty(0,T;L^2(\Omega))$
and
$ v^N\in L^2(0,T;L^6(\Omega))$
yields 
\begin{equation}
    \left\|
    \varepsilon\overline{v\otimes v}
    \right\|_{L^2(0,T;L^{3/2}(\Omega))}
    \leq C\sqrt{\varepsilon}.
\end{equation}
The same bound holds also for $\varepsilon v\otimes v$.

We now consider the vertical transport. Setting 
\[
    A^N(t,x,z)
    :=
    \int_0^z\widetilde v^N(t,x,z')\dz',
\]
the weak representation derived in the definition of weak solutions gives
\bea
    \int_\Omega
    (\xi^Nu^N\otimes v^N):\nabla\Phi\dx\dz
&=
    \int_\Omega
    \xi^Nv^N\otimes v^N:\nabla_H\Phi\dx\dz
    -
    \int_\Omega
    \xi^N\widetilde v^N\otimes v^N:
    \nabla_H\Phi\dx\dz
\\
 & \quad -
    \int_\Omega
    \xi^NA^N\otimes\partial_zv^N:
    \nabla_H\Phi\dx\dz
    +
    \int_\Omega
    \xi^NA^N\otimes\nabla_Hv^N:
    \partial_z\Phi\dx\dz .
\eea
The advantage of introducing $\varepsilon$ in the momentum now becomes
apparent. Since $\xi^N$ is independent of $z$,
\begin{equation}
    (\xi^N+\varepsilon)\widetilde v^N
    =
    (\xi^N+\varepsilon)v^N
    -
    \overline{(\xi^N+\varepsilon)v^N},
\end{equation}
and therefore \eqref{N4} implies
$(\xi^N+\varepsilon)\widetilde v^N
    \to
    (\xi+\varepsilon)\widetilde v
    \mbox{ strongly in }L^2$.
Similarly,
\begin{equation}
    (\xi^N+\varepsilon)A^N
    =
    \int_0^z
    (\xi^N+\varepsilon)\widetilde v^N\,dz'
    \to
    (\xi+\varepsilon)A
    \qquad
    \mbox{strongly in }L^2,
\end{equation}
where
$A=\int_0^z\widetilde v\,dz'$.
It follows that
\begin{equation}
    (\xi^N+\varepsilon)\widetilde v^N\otimes v^N
    \rightharpoonup
    (\xi+\varepsilon)\widetilde v\otimes v,
\mbox{ \ \ and \ \ }
    (\xi^N+\varepsilon)
    A^N\otimes\nabla v^N
    \rightharpoonup
    (\xi+\varepsilon)
    A\otimes\nabla v
\end{equation}
in the corresponding $L^1$ spaces.
Returning from $\xi^N+\varepsilon$ to $\xi^N$ produces only
$\varepsilon$-dependent defects. In particular,
\begin{equation}
    \xi^NA^N\otimes\nabla v^N
    \rightharpoonup
    (\xi+\varepsilon)A\otimes\nabla v
    -
    \varepsilon\overline{A\otimes\nabla v}
\mbox{ \ \ and \ \ }
    \left\|
    \varepsilon\overline{A\otimes\nabla v}
    \right\|_{L^2(0,T;L^1(\Omega))}
    \leq
    C\sqrt{\varepsilon}.
\end{equation}
the terms containing $\widetilde v\otimes v$ and $A\otimes\partial_zv$ are satisfying the same estimate. 

Finally, the regularizing term in \eqref{eq:momentum_approx} is not
identified so far. The facts that 
$\sqrt{\varepsilon}\,
    \nabla_H\xi^N$ is bounded in $L^2$ and that 
    $\nabla_Hv^N$ is bounded in $L^2$ give
\begin{equation}
    \left\|
    \varepsilon
    \overline{
    \nabla_H\xi\cdot\nabla_Hv
    }
    \right\|_{L^1}
    \leq
    C\sqrt{\varepsilon}.
\end{equation}
Consequently, after passing to a subsequence, the limit
$(\xi,v)$ satisfies
\bea
    &\int_0^T\int_\Omega
    (\xi+\varepsilon)v\cdot\partial_t\Phi\dx\dz\dt
+
    \int_0^T\int_\Omega
    \xi v\otimes v:\nabla_H\Phi\dx\dz\dt
    -
    \int_0^T\int_\Omega
    \xi\widetilde v\otimes v:\nabla_H\Phi\dx\dz\dt
\\
  &  -
    \int_0^T\int_\Omega
    \xi
    \left(
    \int_0^z\widetilde v\dz'
    \right)
    \otimes\partial_zv:
    \nabla_H\Phi\dx\dz\dt
+
    \int_0^T\int_\Omega
    \xi
    \left(
    \int_0^z\widetilde v\dz'
    \right)
    \otimes\nabla_Hv:
    \partial_z\Phi\dx\dz\dt \\
&-
    \int_0^T\int_\Omega
    \left(
    \nabla v:\nabla\Phi
    +
    \div_Hv\,\div_H\Phi
    \right)\dx\dz\dt
+
    \int_0^T\int_\Omega
    p_b(\xi)\div_H\Phi\dx\dz\dt \\
  &+
    \mathcal R_\varepsilon(\Phi)
+
    \int_\Omega
    (\xi_0+\varepsilon)v_0\cdot\Phi(0)\dx\dz
    =0
\eea
 for every smooth admissible test function $\Phi$. Here $\mathcal R_\varepsilon$ collects all defects generated in the passage
$N\to\infty$. They are not identified individually since this is not necessary.

The essential observation  for the next approximation level is that $\mathcal R_\varepsilon\longrightarrow0$ as $\varepsilon\to0$
in the dual space of the  test functions used below. More precisely, every
component of $\mathcal R_\varepsilon$ is bounded by $C\sqrt{\varepsilon}$ in the
spaces displayed above.
For the spatial terms, it is sufficient to take test functions satisfying 
\begin{equation}
    \Phi
    \in
    L^\infty_tL^\infty_{x,z}
    \cap
    L^\infty_tW^1_{2+\theta,x}L^\infty_z
    \cap
    L^\infty_tL^\infty_xW^1_{\infty,z} \cap W^1_{2,t}L^2_{x,z}.
\end{equation}
The time derivative term is understood distributionally; in the weak
formulation we initially take smooth compactly supported functions and
extend subsequently the identity by density.

A useful feature of this passage is that no strong convergence of the velocity
gradients is required as $N\to\infty$. All non-compact products
which cannot be identified are multiplied by $\varepsilon$ and therefore form
a remainder vanishing at the next level of approximation. 

The next section provides a Bogovskii estimate, needed uniformly in $\varepsilon$, after which
the compactness mechanism of Section~\ref{sec:sequential-stability} can be applied.

\section{A Bogovskii estimate uniform in $\varepsilon$}
\label{sec:bogovskii-epsilon}

In this section we consider  the limit procedure for $\varepsilon\to0$, while  keeping $b>0$ fixed. The
additional input required by the sequential stability argument is a
higher-integrability estimate for the pressure. Recall that
\[
    p_b(\xi)=\xi^\gamma+b\xi^\Gamma,
    \qquad
    \Gamma>4.
\]
The estimate given in Lemma \eqref{lem:bog} below is obtained by testing the momentum equation with a horizontal
Bogovskii-type potential constructed from the density.

To this end, let $ h:=\frac{1}{|G|}\int_G\xi(t,x)\dx$.
By conservation of mass, $h$ is independent of time. We set
\begin{equation}
    \Psi
    :=
    -\nabla_H(-\Delta_H)^{-1}(\xi-h),
\mbox{ \ \ so that \ \ }
    \div_H\Psi=\xi-h
    \qquad\mbox{in }G.
\end{equation}
Since $\gamma>2$, we fix $\theta>0$ sufficiently small so that $2+\theta<\gamma$.
A Calder\'on--Zygmund estimate yields
\begin{equation}
    \|\nabla_H\Psi\|_{L^{2+\theta}(G)}
    +
    \|\Psi\|_{W^{1}_{2+\theta}(G)}
    \leq
    C\|\xi-h\|_{L^{2+\theta}(G)}.
\end{equation}
In particular, since the horizontal dimension is two,
\begin{equation}
    \Psi\in L^\infty(0,T;L^\infty(G)),
    \qquad
    \nabla_H\Psi
    \in
    L^\infty(0,T;L^{2+\theta}(G)).
\end{equation}

\begin{lem}\label{lem:bog}
Let $T>0$, $0<\varepsilon\leq1$ and let $0\leq b \leq 1$ be fixed. Then there exist constants $C(T)>0$ and $C(T,B)>0$, independent of $\varepsilon$, such that
the solutions constructed above satisfy
\begin{equation}
    \int_0^T\int_G
    \left(
    \xi^{\gamma+1}
    +
    b\xi^{\Gamma+1}
    \right)\dx\dt
    \leq C(T)+C(T,b)\sqrt{\varepsilon}. 
\end{equation}
\end{lem}

\begin{proof}
We test the momentum equation obtained after the passage $N\to\infty$ with
\begin{equation}
    \Phi=(1-z)\Psi.
\end{equation}
This choice is compatible with the boundary condition at $z=1$. Moreover,
$\nabla_H\Phi=(1-z)\nabla_H\Psi$ and 
$\partial_z\Phi=-\Psi$.
Hence, 
\begin{equation}
    \Phi\in L^\infty_tL^\infty_{x,z},
    \quad
    \nabla_H\Phi
    \in
    L^\infty_tL^{2+\theta}_xL^\infty_z
    \mbox{ and }
    \partial_z\Phi
    \in
    L^\infty_tL^\infty_{x,z}.
\end{equation}
In the following, we repeatedly use the energy bounds
\begin{equation}
    \sqrt{\xi}\,v
    \in
    L^\infty(0,T;L^2(\Omega)),
    \quad
    \nabla v
    \in
    L^2(0,T;L^2(\Omega)),
    \quad
    \xi
    \in
    L^\infty(0,T;L^\gamma(G)),
\end{equation}
as well as
\begin{equation}
    \sqrt{\varepsilon}\,v
    \in
    L^\infty(0,T;L^2(\Omega)),
    \quad
    \sqrt{\varepsilon}\,\nabla_H\xi
    \in
    L^2(0,T;L^2(G)).
\end{equation}

By the two-dimensional Sobolev embedding we  have
\begin{equation}
    v
    \in
    L^2(0,T;H^1(G;L^2(0,1)))
    \hookrightarrow
    L^2(0,T;L^{\infty-\theta}(G;L^2(0,1))).
\end{equation}

In the following, we estimate all the terms appearing in the weak momentum equation seperateley. 

\smallskip

\noindent
{\em 1. The pressure term.}
Since $\xi$ and $\Psi$ are independent of $z$, we see that 
\bea
    \int_0^T\int_\Omega
    p_b(\xi)\div_H\Phi\,\dx \dz\dt
    &=
    \int_0^T\int_\Omega
    (1-z)p_b(\xi)(\xi-h)\,\dx \dz\dt
\\
    &=
    \frac12
    \int_0^T\int_G
    \left[
    \xi^{\gamma+1}
    +
    b\xi^{\Gamma+1}
    -
    h\xi^\gamma
    -
    bh\xi^\Gamma
    \right]\dx\dt.
\eea
The last two terms are controlled directly by the energy estimate. Therefore, 
the first two terms give precisely the required higher integrability.

\smallskip

\noindent
{\em 2. The viscous terms.}
We have 
\begin{equation}
    \big|
    \int_0^T\int_\Omega
    \left(
    \nabla v:\nabla\Phi
    +
    \div_Hv\,\div_H\Phi
    \right)\dx\dz\dt
    \big|
    \leq
    C
    \|\nabla v\|_{L^2_{t,x,z}}
    \|\nabla\Phi\|_{L^2_{t,x,z}}
    \leq C(T).
\end{equation}

\smallskip 
\noindent
{\em 3. The defect generated by the artificial viscosity}. 
The passage $N\to\infty$ produces the term
\[
    \varepsilon\,
    \overline{\nabla_H\xi\cdot\nabla_Hv}.
\]
Its contribution is bounded by
\begin{equation}
    \big|
    \int_0^T\int_\Omega
    \varepsilon
    \overline{\nabla_H\xi\cdot\nabla_Hv}
    \,\Phi\,\dx\dz\dt
    \big|
    \leq
    C
    \sqrt{\varepsilon}\,
    \|\sqrt{\varepsilon}\nabla_H\xi\|_{L^2_{t,x}}
    \|\nabla_Hv\|_{L^2_{t,x,z}}
    \|\Phi\|_{L^\infty_{t,x,z}}
    \leq
    C(T,b)\sqrt{\varepsilon}.
\end{equation}
This is the first occurance,  where the $L^2$-bound for $\sqrt{\varepsilon}\nabla_H\xi$ is being used. 
We observe here a "bad" dependence from $b$, which is, however,  controlled by $\varepsilon$.

\smallskip

\noindent
{\em 4. The horizontal convective terms.}
The principal horizontal convective contribution satisfies
\begin{multline}
    \big|
    \int_0^T\int_\Omega
    (\xi+\varepsilon)v\otimes v:\nabla_H\Phi
    \,\dx\dz\dt
    \big|
    \leq
    C
    \left(
    \|\xi\|_{L^\infty_tL^{2+\theta}_x}
    +
    \varepsilon
    \right)
    \|v\|_{L^2_tL^{\infty-\theta}_xL^2_z}^2
    \|\nabla_H\Phi\|_{L^\infty_tL^{2+\theta}_xL^\infty_z}
    \leq C(T).
\end{multline}
The corresponding defect generated by the passage $N\to\infty$ is
$\varepsilon\,\overline{v\otimes v}$ and satisfies
\begin{equation}
    \big|
    \int_0^T\int_\Omega
    \varepsilon\,
    \overline{v\otimes v}:\nabla_H\Phi
    \,\dx\dz\dt
    \big|
    \leq
    C\varepsilon
    \|v\|_{L^2_tL^{\infty-\theta}_xL^2_z}^2
    \|\nabla_H\Phi\|_{L^\infty_tL^{2+\theta}_xL^\infty_z}
    \leq C\varepsilon.
\end{equation}
The same argument applies to the term containing the vertical fluctuation and yields 
\begin{equation}
    \big|
    \int_0^T\int_\Omega
    (\xi+\varepsilon)
    \widetilde v\otimes v:\nabla_H\Phi
    \,\dx\dz\dt
    \big|
    \leq
    C
    \left(
    \|\xi\|_{L^\infty_tL^{2+\theta}_x}
    +
    \varepsilon
    \right)
    \|v\|_{L^2_tL^{\infty-\theta}_xL^2_z}^2
    \|\nabla_H\Phi\|_{L^\infty_tL^{2+\theta}_xL^\infty_z},
\end{equation}
while its defect satisfies
\begin{equation}
    \big|
    \int_0^T\int_\Omega
    \varepsilon\,
    \overline{\widetilde v\otimes v}:
    \nabla_H\Phi\,\dx\dz\dt
    \big|
    \leq C\varepsilon.
\end{equation}

\smallskip

\noindent
{\em 5.  The terms containing the vertical primitive of $\widetilde v$.}
Set
\begin{equation}
    A(t,x,z)
    :=
    \int_0^z\widetilde v(t,x,z')\dz'.
\end{equation}
Combining$\|A\|_{L^2_z} \leq C\|\widetilde v\|_{L^2_z}$ with the horizontal Sobolev embedding, we obtain
\bea
   & \big|
    \int_0^T\int_\Omega
    (\xi+\varepsilon)
    A \otimes \partial_zv:
    \nabla_H\Phi\,\dx\dz\dt
    \big| \\ 
    &=
    \big| 
    \int_0^T\int_\Omega
    (\xi+\varepsilon)
    \widetilde v  \otimes v:
    \nabla_H\Phi\,\dx\dz\dt + 
    \int_0^T\int_\Omega
    (\xi+\varepsilon)
    A\otimes v:
    \nabla_H \partial_z\Phi\,\dx\dz\dt
    \big|
\\
   & \leq
    C
    \left(
    \|\xi\|_{L^\infty_tL^{2+\theta}_x}
    +
    \varepsilon
    \right)
    \|v\|_{L^2_tL^{\infty-\theta}_xL^2_z}^2
    \|\nabla_H\Psi\|_{L^\infty_tL^{2+\theta}_x}
    \leq C(T).
\eea
Similarly,
\begin{multline}
    \big|
    \int_0^T\int_\Omega
    (\xi+\varepsilon)
    A\otimes\nabla_Hv:
    \partial_z\Phi\,\dx\dz\dt
    \big|
\leq
    C
    \|\xi\|_{L^\infty_tL^{2+\theta}_x}
    \|v\|_{L^2_tL^{\infty-\theta}_xL^2_z}
    \|\nabla_Hv\|_{L^2_{t,x,z}}
    \|\Psi\|_{L^\infty_{t,x}}
    +
    C\varepsilon
    \leq C(T).
\end{multline}
Note that in  both cases we used the fact that $\partial_z \Phi = - \Psi$.

The corresponding defects keep exactly the form obtained in the preceding
section, namely 
$\varepsilon\,\overline{A\otimes\partial_zv}$ and  
$\varepsilon\,
    \overline{A\otimes\nabla_Hv}$.
They satisfy
\bea
    &\big|
    \int_0^T\int_\Omega
    \varepsilon
    \overline{A\otimes\partial_zv}:
    \nabla_H\Phi\,\dx\dz\dt
    \big|
    &&\leq C\varepsilon
    \|v\|_{L^2_tL^{\infty-\theta}_xL^2_z}
    \|\partial_zv\|_{L^2}
    \|\nabla_H\Phi\|_{L^\infty_tL^{2+\theta}_x} \quad \mbox{ and }\\
&\big|
    \int_0^T\int_\Omega
    \varepsilon
    \overline{A\otimes\nabla_Hv}:
    \partial_z\Phi\,\dx\dz\dt
    \big|
    &&\leq
    C\varepsilon
    \|v\|_{L^2_tL^2_{x,z}}
    \|\nabla_Hv\|_{L^2_{t,x,z}}
    \|\Psi\|_{L^\infty_{t,x}}
    \leq C\varepsilon.
\eea
Thus all convective defects vanish as $\varepsilon\to0$.

\smallskip

\noindent
{\em 6. The  time derivative.}
It remains to control the term
\begin{equation}
    \int_0^T\int_\Omega
    \partial_t[(\xi+\varepsilon)v]\cdot\Phi\,\dx\dz\dt.
\end{equation}
 Integration by parts in time gives
\begin{equation}
    \int_0^T\int_\Omega
    \partial_t[(\xi+\varepsilon)v]\cdot\Phi\,\dx\dz\dt
    =
    \left.
    \int_\Omega
    (\xi+\varepsilon)v\cdot\Phi\,\dx
    \right|_{t=0}^{t=T}
    -
    \int_0^T\int_\Omega
    (\xi+\varepsilon)v\cdot\partial_t\Phi\,\dx\dz\dt.
\end{equation}
The endpoint terms are controlled by the energy. Indeed,
\bea
    &\big|
    \int_\Omega
    \xi v\cdot\Phi\,\dx
    \big|
    &&\leq
    \|\sqrt{\xi}v\|_{L^2(\Omega)}
    \|\sqrt{\xi}\|_{L^2(G)}
    \|\Psi\|_{L^\infty(G)}, \mbox{ whereas} \\
&\big|
    \varepsilon
    \int_\Omega v\cdot\Phi\,\dx\dz
    \big|
 &&\leq
    C\sqrt{\varepsilon}\,
    \|\sqrt{\varepsilon}v\|_{L^2(\Omega)}
    \|\Psi\|_{L^\infty(G)}.
\eea
Note that, for the time being, for $\varepsilon>0$ the time trace is well posed and, hence, the  above estimates follow.

We now determine $\partial_t\Psi$. Since $h$ is constant in time and
\[
    \partial_t\xi
    =
    -\div_H(\xi\un v)
    +
    \varepsilon\Delta_H\xi,
\]
we obtain 
\begin{equation}
    \partial_t\Psi
    =
    \nabla_H(-\Delta_H)^{-1}
    \div_H(\xi\un v)
    +
    \varepsilon\nabla_H\xi
\mbox{ \ and hence \ }
    \partial_t\Phi
    =
    (1-z)
    \left[
    \nabla_H(-\Delta_H)^{-1}
    \div_H(\xi\un v)
    +
    \varepsilon\nabla_H\xi
    \right].
\end{equation}
Concerning the first term above, a Calder\'on--Zygmund estimate gives
\begin{equation}
    \left\|
    \nabla_H(-\Delta_H)^{-1}
    \div_H(\xi\un v)
    \right\|_{L^2_tL^{2+\theta}_x}
    \leq
    C
    \|\xi\un v\|_{L^2_tL^{2+\theta}_x},
\end{equation}
after choosing $\theta>0$ sufficiently small. Therefore,
\begin{equation}
    \big|
    \int_0^T\int_\Omega
    (\xi+\varepsilon)v\cdot
    (1-z)
    \nabla_H(-\Delta_H)^{-1}
    \div_H(\xi\un v)
    \,\dx\dz\dt
    \big|
    \leq
    C
    \|\xi\|_{L^\infty_tL^{2+\theta}_x}^2
    \|v\|_{L^2_tL^{\infty-\theta}_xL^2_z}^2
    +
    C\varepsilon.
\end{equation}
For the diffusion part of $\partial_t\Psi$, we use
\begin{multline}
    \big|
    \varepsilon
    \int_0^T\int_\Omega
    (\xi+\varepsilon)v\cdot
    (1-z)\nabla_H\xi
    \,\dx\dz\dt
    \big|
    \leq
    C\sqrt{\varepsilon}\,
    \|\sqrt{\varepsilon}\nabla_H\xi\|_{L^2}
\big(\|\sqrt{\varepsilon}v\|_{L^\infty_tL^2} + \|\xi v\|_{L^2_tL^2_{x,z}}\big) \leq C(T,b)\sqrt{\varepsilon}.
\end{multline}
Hence,  the time derivative term is uniformly bounded for $0<\varepsilon\leq1$.

Collecting the preceding estimates we proved that 
\begin{equation}
    \int_0^T\int_G
    \left(
    \xi^{\gamma+1}
    +
    b\xi^{\Gamma+1}
    \right)\dx\dt
    \leq C(T)+C(T,b)\sqrt{\varepsilon},
\end{equation}
uniformly with respect to $\varepsilon$.
\end{proof}

\section{Removal of the artificial diffusion}\label{sec:epsilon-limit}

We finally  consider the most delicate limit in the approximation procedure.
Throughout this section let $b>0$ be fixed and
\[
    p_b(\xi)=\xi^\gamma+b\xi^\Gamma
     \mbox{ for }  \gamma>2 \mbox{ and } \Gamma>4.
\]
Let $\varepsilon_n\to0$ and let $(\xi_n,v_n)$ be the corresponding solutions
constructed in the preceding sections after the passage $N\to\infty$.
For simplicity we write $\varepsilon=\varepsilon_n$, whenever no confusion seems  possible.

The energy estimate and the Bogovskii estimate of the previous sections give,
uniformly with respect to $\varepsilon$,
\begin{equation}
    \xi_n
    \rightharpoonup^\ast
    \xi
    \quad
    \mbox{in }L^\infty(0,T;L^\gamma(G))
 \mbox{ and } 
    v_n\rightharpoonup v
    \quad
    \mbox{ in }L^2(0,T;H^1(\Omega)),
\end{equation}
as well as 
\begin{equation}
    \int_0^T\int_G
    \left(
    \xi_n^{\gamma+1}
    +
    b\xi_n^{\Gamma+1}
    \right)\dx\dt
    \leq C(T)+C(T,b)\sqrt{\varepsilon} .
\end{equation}
Since $b>0$ is fixed, the artificial pressure provides, at this stage,
all additional integrability associated with the exponent $\Gamma>4$.
In particular, no additional restriction on $\gamma$ are  imposed on the physicalpressure exponent.

Our objective is to prove
\begin{equation}
    \xi_n\to\xi
    \qquad
    \mbox{a.e. in }(0,T)\times G,
\end{equation}
and hence strongly in all Lebesgue spaces below the available uniform
integrability. Once this convergence is established, the remaining nonlinear terms can be passed to the limit directly.

\subsection*{Step I Renormalized continuity equation}

Our starting point is the equation
\begin{equation}
    \partial_t\xi_n
    +
    \div_H(\xi_n\un v_n)
    =
    \varepsilon_n\Delta_H\xi_n .
\end{equation}
Set  $L(\xi)=\xi\ln\xi$. Since the approximate density is strictly positive, the renormalized
equation is justified directly and reads as 
\begin{equation}
  \qquad  \partial_tL(\xi_n)
    +
    \div_H(L(\xi_n)\un v_n)
    +
    \xi_n\div_H\un v_n
    -
    \varepsilon_n
    \div_H
    \left(
    L'(\xi_n)\nabla_H\xi_n
    \right)
    +
    \varepsilon_n
    L''(\xi_n)|\nabla_H\xi_n|^2
    =0. \qquad
\end{equation}
Here  $L'(\xi)=\ln\xi+1$,
    $L''(\xi)=\frac1{\xi}$.
The divergence term containing $L'(\xi_n)$ vanishes in the limit
$\varepsilon_n\to0$ in the sense of distributions. This follows from the
energy estimates and the fact that the logarithmic growth of $L'$ is
dominated by any positive power of $\xi$.

On the other hand, the last term above has a favourable sign, i.e., 
\begin{equation}
    \varepsilon_n
    L''(\xi_n)
    |\nabla_H\xi_n|^2
    =
    \varepsilon_n
    \frac{|\nabla_H\xi_n|^2}{\xi_n}
    \geq0.
\end{equation}
Consequently, after extraction of a subsequence,
\begin{equation}
    \varepsilon_n
    \frac{|\nabla_H\xi_n|^2}{\xi_n}
    \rightharpoonup
    \mu
\end{equation}
in the sense of non-negative measures, where
 $\mu\geq0$.

Since $G=\mathbb T^2$, it is convenient to integrate the renormalized
equation in the horizontal variables. We then obtain
\begin{equation}
    \frac{d}{dt}
    \int_G L(\xi_n)\dx
    +
    \int_G
    \xi_n\div_H\un v_n\dx
    +
    \varepsilon_n
    \int_G
    \frac{|\nabla_H\xi_n|^2}{\xi_n}dx
    =0.
\end{equation}
Passing to the weak limit gives
\begin{equation}
    \frac{d}{dt}
    \int_G\overline{L(\xi)}\dx
    +
    \int_G
    \overline{\xi\div_H\un v}\dx
    +
    \int_G \mu
    =0
\end{equation}
in the sense of distributions in time.
On the other hand, the limiting density satisfies
\begin{equation}
    \partial_t\xi+\div_H(\xi\un v)=0.
\end{equation}
Since $\gamma>2$, the regularity established above is sufficient to
renormalize this equation. Therefore, 
\begin{equation}
    \frac{d}{dt}
    \int_G L(\xi)\dx
    +
    \int_G
    \xi\div_H\un v\dx
    =0.
\end{equation}
Thus the strong convergence of the density will follow once we will have shown that
the defect
\begin{equation}
    \overline{\xi\div_H\un v}
    -
    \xi\div_H\un v
\end{equation}
is non-negative. Note that this is precisely the role of the effective viscous flux.

\subsection*{Step II The effective viscous flux}

We use here the same normalisation as in Section~\ref{sec:sequential-stability} and define
\begin{equation}
    G_n
    :=
    \div_H\un v_n-p_b(\xi_n).
\end{equation}
Applying $\div_H$ to the horizontal momentum equation gives an elliptic
equation of the same form as in Section~\ref{sec:sequential-stability}, namely 
\begin{equation}
    -(\mu_0\partial_z^2+\mu_1\Delta_H)
    \left[
    \div_Hv_n-p_b(\xi_n)
    \right]
    =
    -\div_HD_n
    +
    \mathcal R_n,
\end{equation}
where
$D_n
    =
    \partial_t(\xi_nv_n)
    +
    \div(\xi_nu_n\otimes v_n)
    +
    \varepsilon_n
    (\nabla_H\xi_n\cdot\nabla_H)v_n$.
The term $\mathcal R_n$ collects the defects already generated in the
passage $N\to\infty$. 

As in Step I of Section~\ref{sec:sequential-stability}, let us introduce
$\mathbbm 1_\sigma\in C^\infty_c(0,1)$ such that
\begin{equation}
    0\leq\mathbbm 1_\sigma\leq1,
    \qquad
    \mathbbm 1_\sigma=1
    \quad\mbox{on }(\sigma,1-\sigma),
\end{equation}
and
   $ |\partial_z\mathbbm 1_\sigma|
    \leq\frac{C}{\sigma}$ as well as 
    $|\partial_z^2\mathbbm 1_\sigma|
    \leq\frac{C}{\sigma^2}$.
The derivatives are supported in the boundary layers
$(0,\sigma)\cup(1-\sigma,1)$.
Exactly as in \eqref{eq:G-decomposition}, we decompose $G_n$ as  
\begin{equation}
    G_n
    =
    G_{0,n}
    +
    G_{1,n}
    +
    G_{2,n}
    +
    G_{{\rm def},n}.
\end{equation}
The first three terms have precisely the same meaning as in Section~\ref{sec:sequential-stability}; the term 
$G_{{\rm def},n}$ contains the terms inherited from the passage
$N\to\infty$.

In this section the effective flux is multiplied directly by $\xi_n$ rather
than by the truncation $T_k(\xi_n)$. For fixed $b>0$, this is justified by the
additional integrability supplied by the artificial exponent $\Gamma>4$ and
the Bogovskii estimate.

\subsubsection*{1. The boundary layer term $G_{0,n}$}

The treatment of this term is analogue to the term $G_0$ in Step I of Section~\ref{sec:sequential-stability}. The only
difference is that the multiplier is now $\xi_n$. Using the higher
integrability obtained in the preceding section, we find
\begin{equation}
    \big|
    \int_0^T\int_G
    \xi_nG_{0,n}\dx\dt
    \big|
    \leq
    \omega_0(\sigma),
\end{equation}
where $\omega_0(\sigma)\to0$ as $\sigma\to0$,
uniformly with respect to $\varepsilon_n$. Indeed, the pressure part is controlled by
\begin{equation}
    \int_0^T\int_G
    \xi_n p_b(\xi_n)\dx\dt
    =
    \int_0^T\int_G
    \left(
    \xi_n^{\gamma+1}
    +
    b\xi_n^{\Gamma+1}
    \right)\dx\dt,
\end{equation}
whereas the viscous part follows from
$\xi_n\in L^\infty_tL^{2+\theta}_x$ and
$\nabla v_n\in L^2$, combined  with the vanishing measure of the boundary
layers.

Consequently,
\begin{equation}
    \overline{\xi G_0}
    =
    \xi\,\overline{G_0} \mbox{ \ \ after letting $\sigma\to0$.}
\end{equation}

\subsubsection*{2. Compactness of $G_{1,n}$}

We use here  the same mechanism as in Step II of
Section~\ref{sec:sequential-stability}. For fixed
$\sigma>0$, the term  
\begin{equation}
    A_{n,\sigma}
    :=
    (-\Delta_H)^{-1}
    \big(
    \int_0^1
    \partial_z^2\mathbbm 1_\sigma
    \left(
    \div_Hv_n-p_b(\xi_n)
    \right)\dz
    \big)
\end{equation}
is bounded in $L^p(0,T;W^2_p(G))$
for some $p>1$. On the other hand,
\begin{equation}
    \partial_t\xi_n
    =
    -\div_H(\xi_n\un v_n)
    +
    \varepsilon_n\Delta_H\xi_n
\end{equation}
is uniformly bounded in $n$ in a Sobolev space of negative order. The diffusion
term does not deteriorate this estimate since
\begin{equation}
    \varepsilon_n\nabla_H\xi_n
    =
    \sqrt{\varepsilon_n}
    \left(
    \sqrt{\varepsilon_n}\,\nabla_H\xi_n
    \right)
    \longrightarrow0
\end{equation}
in $L^2$.
The same  argument as in Step II of Section~\ref{sec:sequential-stability}
therefore gives
\begin{equation}
    \overline{\xi G_1}
    =
    \xi\,\overline{G_1}.
\end{equation}
Thus $G_1$ produces no effective-flux defect.

\subsection*{Step III Terms produced by $\varepsilon$}

Before considering the transport term in detail, we isolate the terms which have no
counterpart in the exact system.
The direct artificial-viscosity contribution is given by
\begin{equation}
    G_{23,n}
    :=
    (-\Delta_H)^{-1}\div_H
    \int_0^1
    \varepsilon_n
    (\nabla_H\xi_n\cdot\nabla_H)v_n
    \mathbbm 1_\sigma\dz.
\end{equation}
Note that 
\begin{equation}
    \big\|
    \int_0^1
    \varepsilon_n
    (\nabla_H\xi_n\cdot\nabla_H)v_n\dz
    \big\|_{L^1_tL^1_x}
    \leq
    C\sqrt{\varepsilon_n}.
\end{equation}
Indeed,
\begin{equation}
    \varepsilon_n
    \|\nabla_H\xi_n\|_{L^2}
    \|\nabla_Hv_n\|_{L^2}
    =
    \sqrt{\varepsilon_n}
    \|\sqrt{\varepsilon_n}\nabla_H\xi_n\|_{L^2}
    \|\nabla_Hv_n\|_{L^2}.
\end{equation}

The  mapping
$(-\Delta_H)^{-1}\div_H:
    L^1(G)\longrightarrow L^{2}(G)$
is bounded on the torus, hence
\begin{equation}
    \|G_{23,n}\|_{L^1_tL^q_x}
    \leq
    C_q\sqrt{\varepsilon_n}
    \qquad
    \mbox{for every }q<2.
\end{equation}
Choosing $q<2$ such that its conjugate exponent satisfies
$q'<2+\theta$, we obtain
\begin{equation}
    \big|
    \int_0^T\int_G
    \xi_nG_{23,n}\dx\dt
    \big|
    \leq
    C\sqrt{\varepsilon_n}
    \longrightarrow0.
\end{equation}

We also recall explicitly the defects generated by the passage
$N\to\infty$. To avoid possible confusion with  the weak limit obtained before and the present one for 
limit $\varepsilon_n\to0$, we set 
\begin{equation}
\begin{array}{ll}
    \mathcal Q^{hh}_{\varepsilon}
    :=
    \varepsilon
    \left(
    \overline{v\otimes v}^{\,N}
    -
    v\otimes v
    \right),
    &
    \mathcal Q^{fh}_{\varepsilon}
    :=
    \varepsilon
    \left(
    \overline{\widetilde v\otimes v}^{\,N}
    -
    \widetilde v\otimes v
    \right),
    \\[6pt]
    \mathcal Q^{z}_{\varepsilon}
    :=
    \varepsilon
    \left(
    \overline{
    A\otimes\partial_zv
    }^{\,N}
    -
    A\otimes\partial_zv
    \right),
    &
    \mathcal Q^{H}_{\varepsilon}
    :=
    \varepsilon
    \left(
    \overline{
    A\otimes\nabla_Hv
    }^{\,N}
    -
    A\otimes\nabla_Hv
    \right),
\end{array}
\end{equation}
where
\begin{equation}
    A=\int_0^z\widetilde v\dz'.
\end{equation}
In addition, there is  the artificial-viscosity defect given by 
\begin{equation}
    \mathcal Q^{\rm vis}_{\varepsilon}
    =
    \varepsilon
    \overline{
    \nabla_H\xi\cdot\nabla_Hv
    }^{\,N}.
\end{equation}

The estimates of the preceding section imply that these quantities tend to
zero in spaces, which are dual to spaces related to effective-flux test functions. Since, at the
present stage,
\begin{equation}
    \xi_n\in L^\infty(0,T;L^{2+\theta}(G)),
\end{equation}
their contribution to
$\overline{\xi G}-\xi\overline G$ vanish as $\varepsilon_n\to0$.

Finally, the regularized inertia
    $\partial_t((\xi_n+\varepsilon_n)v_n)$
contains the additional term
$\partial_t(\varepsilon_nv_n)$. The fact that 
$\sqrt{\varepsilon_n}v_n
    \in
    L^\infty(0,T;L^2(\Omega))$,
yields
\begin{equation}
    \varepsilon_nv_n\to0
    \quad
    \mbox{ strongly in }L^\infty(0,T;L^2(\Omega)).
\end{equation}
Its contribution will therefore vanish in the two-dimensional transport
block considered below.

\subsection*{Step IV The vertical boundary term $G_{222}$}

As in Section~\ref{sec:sequential-stability}, we write
\begin{equation}
    G_{22,n}=G_{221,n}+G_{222,n},
\end{equation}
where
\begin{equation}
    G_{222,n}
    =
    -
    (-\Delta_H)^{-1}\div_H
    \int_0^1
    (\xi_nw_nv_n)
    \partial_z\mathbbm 1_\sigma\dz.
\end{equation}
Using
\begin{equation}
    \xi_nw_n
    =
    -
    \div_H
    \big(
    \xi_n\int_0^z\widetilde v_n\dz'
    \big ),
\end{equation}
we obtain exactly the same decomposition as in 
\eqref{eq:G222-decomp} of  Section~\ref{sec:sequential-stability}, i.e., 
\bea
    G_{222,n}
    &=
    (-\Delta_H)^{-1}\div_H
    \int_0^1
    \div_H
    \big(
    \xi_n
    \int_0^z\widetilde v_n\dz'
    \otimes v_n
    \big)
    \partial_z\mathbbm 1_\sigma\dz
\\
    &-
    (-\Delta_H)^{-1}\div_H
    \int_0^1
    \left(
    \xi_n
    \int_0^z\widetilde v_n\dz'
    \right)
    \nabla_Hv_n
    \partial_z\mathbbm 1_\sigma\dz.
\eea
The argument here is similar to the one given in the  proof of the estimate
\eqref{s3a}, however, with an important difference.  The present expression is
paired with an additional factor $\xi_n$. Thus,  we require to control  $\xi_n^2$.

Since $b>0$ is fixed and $\Gamma>4$, we may choose $\delta>0$ such that $4+2\delta<\Gamma$.
Consequently,
\begin{equation}
    \|\xi_n^2\|_{L^\infty_tL^{2+\delta}_x}
    \leq C(b).
\end{equation}
Repeating the boundary-layer estimate of Section~\ref{sec:sequential-stability} gives
\bea
    \big|
    \int_0^T\int_G
    \xi_nG_{222,n}\dx\dt
    \big|
    &\leq
    C(b)
    \|\xi_n^2\|_{L^\infty_tL^{2+\delta}_x}
    \|v_n\|^2_{L^2_tL^{4-\theta}_xL^\infty_z}
    \sigma^\alpha
\\
    & \quad +
    C(b)
    \|\xi_n^2\|_{L^\infty_tL^{2+\delta}_x}
    \|v_n\|_{L^2_tL^{\infty-\theta}_xL^{2+\theta}_z}
    \|\nabla v_n\|_{L^2}
    \sigma^\alpha,
\eea
for some $\alpha>0$. Hence, 
\begin{equation}
    \big|
    \int_0^T\int_G
    \xi_nG_{222,n}\dx\dt
    \big|
    \leq C(b)\sigma^\alpha.
\end{equation}
Thus $G_{222}$ produces no defect after letting $\sigma\to0$. 

Let us emphasize at this point   that the additional integrability used here 
is due only to  the artificial exponent $\Gamma>4$ and  not to  the physical exponent $\gamma$. This distinction is essential for the 
final passage $b\to0$.

\subsection*{Step V The fluctuation part of $G_{221}$}

In the following, we consider the part containing the fluctuation structure identified in Section~\ref{sec:sequential-stability}.

First of all, note that the vertical cut-off may be removed. Indeed,
\begin{equation}
    \xi_n^2
    \int_0^1|v_n|^2\dz
    \in
    L^{1+\theta}((0,T)\times G).
\end{equation}
Let us note that this estimate does not require $\gamma>4$. To see this, we write
\begin{equation}
    \xi_n^2
    \int_0^1|v_n|^2\dz
    =
    \big[
    \xi_n^{1/2}
    \left(
    \int_0^1|v_n|^2\dz
    \right)^{1/2}
    \big]
    \big(
    \int_0^1|v_n|^2\dz
    \big)^{1/2}
    \xi_n^{3/2}.
\end{equation}
Knowing that
\begin{equation}
    \xi_n^{1/2}
    \big(
    \int_0^1|v_n|^2\dz
    \big)^{1/2}
    \in
    L^\infty_tL^2_x,
\quad \mbox{ and } \quad 
    \big(
    \int_0^1|v_n|^2\dz
    \big)^{1/2}
    \in
    L^2_tL^{\infty-\theta}_x,
\end{equation}
the Bogovskii estimate and the asuumption $\gamma>2$ imply
\begin{equation}
    \xi_n^{3/2}
    \in
    L^{2+\theta}((0,T)\times G).
\end{equation}
Hence, the claim follows.

Consequently,
\begin{equation}
    G_{221,n}
    =
    (-\Delta_H)^{-1}
    \div_H\div_H
    \left(
    \xi_n\un v_n\otimes\un v_n
    \right)
    +
    \mathcal F_n
    +
    o_\sigma(1),
\end{equation}
where
$$\mathcal F_n
    :=
    (-\Delta_H)^{-1}
    \div_H\div_H
    (
    \xi_n
    \int_0^1
    \widetilde v_n\otimes\widetilde v_n\dz
    ).$$
The first term belongs to the purely two-dimensional transport block and
will be treated in the following Step VI. We concentrate here on the term $\mathcal F_n$.

Let
\begin{equation}
    U_n
    =
    (\widetilde v_n)_\sigma
    =
    \pi_\sigma\ast_{t,x}\widetilde v_n,
\end{equation}
as in \eqref{U-mol}. Since the multiplier is now $\xi_n$ itself, the
decomposition corresponding to \eqref{eq:s22} is now simpler as before. Hence,  
\bea
    \xi_n\mathcal F_n
    &=
    \xi_n
    \big[
    (-\Delta_H)^{-1}
    \div_H\div_H
    \big(
    \xi_n
    \int_0^1
    U_n\otimes U_n\dz
    \big)
    \big]
\\
    & \quad +
    \xi_n
    \big[
    (-\Delta_H)^{-1}
    \div_H\div_H
    \big(
    \xi_n
    \int_0^1
    \big(
    \widetilde v_n\otimes\widetilde v_n
    -
    U_n\otimes U_n
    \big)\dz
    \big)
    \big] =: J_1 +J_3. 
\eea
Nothe that we do not have here an analogue of $J_2$ in  \eqref{eq:s22}. This  term was generated
in Section~\ref{sec:sequential-stability} by $T_k(\xi)-\xi$ but no truncation is needed in the context of the present
$\varepsilon$-limit.

For treating $J_1$ we use the calculation from Step IV in 
Section~\ref{sec:sequential-stability}. Set 
\begin{equation}
    \Delta_H\phi_n=\xi_n-h,
\end{equation}
where $h$ is the conserved mean density. The terms containing $h$ are
compact and do not contribute to the defect. The principal part satisfies
\bea
    \overline{
    \Delta_H\phi
    \big[
    -
    (-\Delta_H)^{-1}
    \div_H\div_H
    \big(
    \Delta_H\phi
    \int_0^1U\otimes U\,dz
    \big)
    \big]
    }
&-
    \Delta_H\phi
    \big[
    -
    (-\Delta_H)^{-1}
    \div_H\div_H
    \big(
    \Delta_H\phi
    \int_0^1U\otimes U\,dz
    \big)
    \big]
\\
    &=
    \int_0^1
    \big(
    \overline{
    |\nabla_H(U\cdot\nabla_H\phi)|^2
    }
    -
    |\nabla_H(U\cdot\nabla_H\phi)|^2
    \big)\dz
    \geq0.
\eea
The above calculation is based on the arguments  established in
Step IV of Section~\ref{sec:sequential-stability}. In fact, the equality modulo compact terms and the cancellation of the terms in
which a derivative falls on $U$ are already established there. We do not repeat again the arguments here  in detail.  

It remains to remove the mollification, i.e., to control the term $J_3$. Our argument relies on  Lemma~\ref{lem:J3}.
Observe that
\begin{equation}
    \xi_n\int_0^1|v_n|^2\,dz
    \in
    L^\infty(0,T;L^1(G))
    \cap
    L^1(0,T;L^{2+\theta}(G)).
\end{equation}
Interpolation gives, for some $\eta>0$,
\begin{equation}
    \xi_n\int_0^1|v_n|^2\,dz
    \in
    L^{3/2+\eta}((0,T)\times G).
\end{equation}
On the other hand, Lemma~\ref{lem:J3} gives the weighted $L^1$-smallness
of the mollification error. Interpolating the two bounds, we obtain,
for some $\alpha>0$,
\begin{equation}
    \big\|
    \xi_n
    \int_0^1
    |\widetilde v_n-U_n|^2\dz
    \big\|_{L^{3/2-\alpha}}
    \leq
    \omega(\sigma),
\end{equation}
where
    $\omega(\sigma)\to0$
as $\sigma\to0$. 
As in the estimate of $J_3$ in Section~\ref{sec:sequential-stability}, we now obtain
\begin{equation}
    \|J_3\|_{L^1}
    \leq
    C\omega(\sigma)^\alpha.
\end{equation}
Thus the fluctuation part of $G_{221}$ contributes only the non-negative
defect given  in Section~\ref{sec:sequential-stability}.

\subsection*{Step VI The two-dimensional transport block}

It remains to analyze the part,  which, in the exact system of Section~\ref{sec:sequential-stability},
reduces to the classical two-dimensional effective-flux calculation.
Let us emphasize  that the following  proof differs substantially from the arguments given in  Section~\ref{sec:sequential-stability}.

Due to  the vertical cut-off, we set 
\begin{equation}
    V_{n,\sigma}
    :=
    \int_0^1
    v_n\mathbbm 1_\sigma\,dz.
\end{equation}
The relevant combination of the time derivative, the horizontal
convective term, and the artificial diffusion is given by 
\begin{equation}
    \mathcal T_{n,\sigma}
    :=
    \partial_t(\xi_nV_{n,\sigma})
    +
    \div_H
    \left(
    \xi_n\un v_n\otimes V_{n,\sigma}
    \right)
    +
    \varepsilon_n
    (\nabla_H\xi_n\cdot\nabla_H)V_{n,\sigma}.
\end{equation}
By the continuity equation, we rewrite the above equality  as
\begin{equation}
    \mathcal T_{n,\sigma}
    =
    \xi_n
    \left(
    \partial_tV_{n,\sigma}
    +
    \un v_n\cdot\nabla_HV_{n,\sigma}
    \right)
    +
    \varepsilon_n
    \div_H
    \left(
    V_{n,\sigma}\otimes\nabla_H\xi_n
    \right).
\end{equation}
The second term is negligible, i.e., 
\begin{equation}
    \varepsilon_n
    V_{n,\sigma}\otimes\nabla_H\xi_n
    =
    \sqrt{\varepsilon_n}\,
    V_{n,\sigma}
    \otimes
    \left(
    \sqrt{\varepsilon_n}\nabla_H\xi_n
    \right),
\end{equation}
and tends hence to zero in a Sobolev space of negative order. 

The difficulty here is that $V_{n,\sigma}$ itself is not sufficiently compact
in time. We therefore introduce a second regularization by 
\begin{equation}
    V_{n,\sigma,\eta}
    :=
    \pi_\eta^t\ast\pi_\eta^x\ast V_{n,\sigma}.
\end{equation}
The parameters $\sigma$ and $\eta$ are kept independent at this stage.
For fixed $\sigma>0$, the weighted compactness result
\eqref{eq:Vsigma-appendix} from Appendix~\ref{sec:weighted-compactness}
gives
\begin{equation}
\label{eq:Vsigma-small-main}
    \|\xi_n(V_{n,\sigma}-V_{n,\sigma,\eta})\|_{L^2((0,T)\times G)}
    \longrightarrow0
\end{equation}
as $\eta\to0$, uniformly with respect to $n$. Here we used the additional
integrability factor supplied by the artificial pressure for  fixed $b>0$.

More specifically, the time-derivative contribution satisfies
\bea \label{6.60}
    \int_0^T&\int_G
    (-\Delta_H)^{-1}\div_H
    \partial_t
    \left(
    \xi_n(V_{n,\sigma}-V_{n,\sigma,\eta})
    \right)
    \xi_n\phi\dx\dt
\\
    &=
    -
    \int_0^T\int_G
    (-\Delta_H)^{-1}\div_H
    \left(
    \xi_n(V_{n,\sigma}-V_{n,\sigma,\eta})
    \right)
    \partial_t\xi_n\,\phi\dx\dt
    +
    {\rm l.o.t.}
\eea
Using the fact that
\begin{equation}
    \partial_t\xi_n
    =
    -\div_H(\xi_n\un v_n)
    +
    \varepsilon_n\Delta_H\xi_n,
\end{equation}
we see that the left hand side of \eqref{6.60} is bounded by 
\begin{equation}
    C
    \|\xi_n(V_{n,\sigma}-V_{n,\sigma,\eta})\|_{L^2}
    \times
    \left(
    \|\xi_n\un v_n\|_{L^2}
    +
    \sqrt{\varepsilon_n}
    \|\sqrt{\varepsilon_n}\nabla_H\xi_n\|_{L^2}
    \right)
    +
    {\rm l.o.t.}.
\end{equation}
Hence, this contribution tends to zero uniformly in $n$ as $\eta\to0$. The corresponding convective terms are estimated in the same
way.

We are therefore reduced to consider the fully regularized quantity
$V_{n,\sigma,\eta}$. For fixed $\sigma,\eta>0$, convolution in $(t,x)$
gives strong compactness of
\begin{equation}
    V_{n,\sigma,\eta}
    \quad \mbox{ and } \quad 
    \partial_tV_{n,\sigma,\eta}
    \quad \mbox{ and }
    \nabla_HV_{n,\sigma,\eta}.
\end{equation}
At the same time, the high spatial integrability of $\xi_n$ and the control of $\partial_t\xi_n$ in a Sobolev space of negative order 
imply
\begin{equation}
    (-\Delta_H)^{-1}\div_H\xi_n
    \longrightarrow
    (-\Delta_H)^{-1}\div_H\xi
\mbox{ \ \ 
strongly in \ \ }
    L^{\infty-\theta}(0,T;L^\infty(G)).
\end{equation}
Therefore, for every fixed smooth $\phi$,
\begin{multline}
    \int_0^T\int_G
    (-\Delta_H)^{-1}\div_H
    \left[
    \xi_n
    \left(
    \partial_tV_{n,\sigma,\eta}
    +
    \un v_n\cdot\nabla_HV_{n,\sigma,\eta}
    \right)
    \right]
    \xi_n\phi\dx\dt
\\
    \longrightarrow
    \int_0^T\int_G
    (-\Delta_H)^{-1}\div_H
    \left[
    \xi
    \left(
    \partial_tV_{\sigma,\eta}
    +
    \un v\cdot\nabla_HV_{\sigma,\eta}
    \right)
    \right]
    \xi\phi\dx\dt .
\end{multline}
We deduced that  this part does not produce effective-flux defects.

The additional regularized-inertia contribution
$\partial_t(\varepsilon_nV_{n,\sigma})$ is treated in the same way by integration by parts. Since
\begin{equation}
    \varepsilon_nV_{n,\sigma}
    =
    \sqrt{\varepsilon_n}
    \left(
    \sqrt{\varepsilon_n}V_{n,\sigma}
    \right)
    \longrightarrow0
\end{equation}
strongly, its contribution vanishes also.

We may now let, successively,
$ n\to\infty$, $\eta\to0$, $\sigma\to0$.
We proved  that the entire two-dimensional transport block does not produce a 
defect. This is the $\varepsilon>0$ counterpart of the 
two-dimensional cancellation used at the end of Step IV in Section~\ref{sec:sequential-stability}.

\subsection*{Step VII Conclusion}

Collecting the preceding steps, we obtain
\begin{equation}
    \overline{\xi\div_H\un v}
    -
    \xi\div_H\un v
    =
    \mathcal D_p+\mathcal D_{\rm fl},
\end{equation}
where $\mathcal D_p
    :=
    \overline{\xi p_b(\xi)}
    -
    \xi\,\overline{p_b(\xi)}$
is the pressure defect and
\begin{equation}
    \mathcal D_{\rm fl}
    :=
    \int_0^1
    \left(
    \overline{
    |\nabla_H(U\cdot\nabla_H\phi)|^2
    }
    -
    |\nabla_H(U\cdot\nabla_H\phi)|^2
    \right)\dz
\end{equation}
is the defect generated by the vertical fluctuations.

Both of the terms $\mathcal D_p$ and $\mathcal D_{\rm fl}$ are indeed non-negative. This is  seen for the  second term by the
weak lower semicontinuity established in Step IV of Section~\ref{sec:sequential-stability}. For the
pressure term, denote by  $\nu_{t,x}$ the Young measure generated by $\xi_n$, and observe that 
\begin{equation}
    \mathcal D_p
    =
    \langle\nu,zp_b(z)\rangle
    -
    \langle\nu,z\rangle
    \langle\nu,p_b(z)\rangle
    =
    \frac12
    \int_0^\infty\int_0^\infty
    (z-y)
    \bigl(
    p_b(z)-p_b(y)
    \bigr)
    \,d\nu(z)\,d\nu(y)
    \geq0,\qquad
\end{equation}
since  $p_b$ is increasing.

Returning to the two renormalized continuity equations from Step I, we
therefore obtain
\begin{equation}
    \frac{d}{dt}
    \int_G
    \left(
    \overline{L(\xi)}-L(\xi)
    \right)\dx
    +
    \int_G\mathcal D_p\dx
    +
    \int_G\mathcal D_{\rm fl}\dx
    +
    \int_G \mu
    =0.
\end{equation}
All terms except the time derivative are non-negative. Moreover, we have 
\begin{equation}
    \overline{L(\xi)}-L(\xi)\geq0
\end{equation}
by convexity, and the initial approximation is chosen so that this defect
vanishes at $t=0$. It follows that
$\overline{L(\xi)}=L(\xi)
    \mbox{ a.e. in }(0,T)\times G$.
Since $L(\xi)=\xi\ln\xi$ is strictly convex,
$\xi_n\to\xi
    \mbox{ a.e. in }(0,T)\times G.$
The higher-integrability estimate then implies that 
\begin{equation}
    \xi_n\to\xi
    \quad
    \mbox{ strongly in }
    L^q((0,T)\times G)
\end{equation}
for every $q<\Gamma+1$, with constants depending on the fixed parameter
$b$. In particular,
\begin{equation}
    p_b(\xi_n)\to p_b(\xi)
    \quad
    \mbox{ strongly in }L^1((0,T)\times G).
\end{equation}

All terms multiplied by $\varepsilon_n$ vanish by the estimates established
above. We may therefore pass to the limit in the weak momentum equation
and obtain a weak solution of the primitive system with pressure
\begin{equation}
    p_b(\xi)=\xi^\gamma+b\xi^\Gamma.
\end{equation}

The artificial exponent $\Gamma>4$ is no longer needed beyond this stage;
the physical exponent has only been assumed to satisfy  $\gamma>2$.
The artificial pressure $b\xi^\Gamma$ will be removed in the final
approximation step given in the following section.

\section{The proof of Theorem \ref{thm:main}}
\label{sec:b-limit}

In this section we present the final approximation step removing  the artificial pressure term and aim to pass from
\[
    p_b(\xi)=\xi^\gamma+b\xi^\Gamma
\]
to the physical pressure $\xi^\gamma$. To this end, let $b_n\to0$ and denote by
$(\xi_n,v_n)$ the solutions obtained in Section~\ref{sec:epsilon-limit}
with $b=b_n$. The initial approximations are chosen such  that
\begin{equation}
\label{eq:b-initial-approx}
    \xi_{0,n}\to\xi_0\quad\mbox{in }L^\gamma(G),
    \quad \mbox{ and } \quad 
    b_n\int_G\xi_{0,n}^\Gamma\,dx\to0,
\end{equation}
and such that the initial momenta converge with the corresponding kinetic energies.
The energy inequality gives, uniformly in $n$,
\begin{equation}
\label{eq:b-uniform-energy}
    \|\xi_n\|_{L^\infty_tL^\gamma_x}
    +
    \|\sqrt{\xi_n}v_n\|_{L^\infty_tL^2_{x,z}}
    +
    \|v_n\|_{L^2_tH^1_{x,z}}
    \leq C.
\end{equation}
Repeating the Bogovskii argument of Section~\ref{sec:bogovskii-epsilon}
after the artificial diffusion has already been removed yields the
$b$-uniform estimate
\begin{equation}
\label{eq:b-uniform-bogovskii}
    \int_0^T\int_G
    \left(
    \xi_n^{\gamma+1}
    +
    b_n\xi_n^{\Gamma+1}
    \right)\dx\dt
    \leq C(T),
\end{equation}
for a constant  $C(T)$ independent of $n$.

The artificial pressure vanishes strongly. Indeed, with
$p=(\Gamma+1)/\Gamma$,
\begin{align}
\|b_n\xi_n^\Gamma\|_{L^p((0,T)\times G)}^p
&=
 b_n^{(\Gamma+1)/\Gamma}
 \int_0^T\int_G\xi_n^{\Gamma+1}\dx\dt
=
 b_n^{1/\Gamma}
 \big(
 b_n\int_0^T\int_G\xi_n^{\Gamma+1}\dx\dt
 \big)
\leq C b_n^{1/\Gamma}.
\end{align}
Consequently,
\begin{equation}
\label{eq:artificial-pressure-vanishes}
    b_n\xi_n^\Gamma\to0
    \quad\mbox{ strongly in } \quad 
    L^{(\Gamma+1)/\Gamma}((0,T)\times G),
\end{equation}
and hence also in $L^1((0,T)\times G)$.

We now apply the sequential stability mechanism from
Section~\ref{sec:sequential-stability}. The effective flux is given by 
\begin{equation}
    G_n
    =
    \div_H\un v_n
    -\xi_n^\gamma
    -b_n\xi_n^\Gamma.
\end{equation}
The fluctuation part is treated by  the preceding compactness arguments.
The pressure defect is
non-negative, since both functions
$ z\mapsto z^\gamma$ and 
   $ z\mapsto b_nz^\Gamma$
are non-decreasing. Equivalently, the artificial-pressure contribution
can be kept in the monotonicity defect and then discarded due to 
\eqref{eq:artificial-pressure-vanishes}. We therefore obtain
\begin{equation}
\label{eq:b-ae-density}
    \xi_n\to\xi
    \qquad\mbox{a.e. in }(0,T)\times G.
\end{equation}
Together with \eqref{eq:b-uniform-bogovskii}, we deduce 
\begin{equation}
\label{eq:b-strong-density}
    \xi_n\to\xi
    \quad\mbox{ strongly in }L^q((0,T)\times G)
    \quad\mbox{for every }1\leq q<\gamma+1.
\end{equation}
In particular,
\begin{equation}
    \xi_n^\gamma\to\xi^\gamma
    \quad\mbox{ strongly in }L^1((0,T)\times G).
\end{equation}
The momentum compactness obtained in
Section~\ref{sec:sequential-stability}, combined  with
\eqref{eq:artificial-pressure-vanishes}, allows us to pass to the limit in
the remaining terms of the weak formulation. Similarly as in Section \ref{sec:sequential-stability}
we  obtain that
$\sqrt{\xi_n} v_n \to \sqrt{\xi} v$ strongly in $L^1((0,T)\times \Omega)$.
But also $\sqrt{\xi_n} v_n \in L^\infty_t L^2_{x,z} \cap L^2_tL^{12/5}_{x,z}
\subset L^{2+\theta}_{t,x,z}$.  Hence,  
\begin{equation}
    \sqrt{\xi_n} v_n \to \sqrt{\xi} v \quad\mbox{ strongly in }L^2((0,T)\times \Omega), 
\end{equation}
which implies that
\begin{equation}
    \xi_n v_n \otimes v_n \rightharpoonup \xi v \otimes v \quad\mbox{ weakly in }L^{1+\theta}((0,T)\times \Omega).
\end{equation}
and even strongly. The most restrictive terms related to $\xi w$ require the following argumentation. We  need to show that 
\begin{equation}
    \xi_n \int_0^z \widetilde v_n \dz' \to 
    \xi \int_0^z \widetilde v \dz'\quad\mbox{ strongly in }L^2((0,T)\times \Omega)
\end{equation}
The pointwise convergence is clear.  We need to show in addition that the above sequence is indeed bounded in $L^{2+\theta}_{t,x,z}$. 
Note that here  the time integrability is crucial. The problem reduces then to the question whether
\begin{equation}\label{in:2+0}
    \xi_n^2 (\int_0^1 v_n \dz)^2 \in L^{1+\theta}((0,T)\times G).
\end{equation}
To this end, observe  that
\bea
\| \xi^2_n \int_0^1 v_n^2 \dz \|_{L^{1+\theta}} &\leq
  \| \xi^{3/2}_n \cdot \xi_n^{1/2} (\int_0^1 v_n^2 \dz)^{1/2} \cdot (\int_0^1 v_n^2 \dz)^{1/2}  \|_{L^{1+\theta}}  
  \\
  &\leq
  \|\xi_n^{3/2}\|_{L^{2+\theta}_tL^{2+\theta}_x} \|\xi_n^{1/2} (\int_0^1 v_n^2 \dz)^{1/2}\|_{L^\infty_t L^2_x}
  \|(\int_0^1 v_n^2 \dz)^{1/2}\|_{L^2_tL^{\infty-\theta}_x}.
\eea
Since $\xi_n \in L^{\gamma+1}_{t,x}$ with $\gamma >2$, the above right hand side is bounded and we obtain (\ref{in:2+0}). 
We thus conclude that
\begin{equation}
    \xi_n \int_0^z \widetilde v_n \dz' \otimes \nabla v_n \rightharpoonup 
    \xi \int_0^z \widetilde v \dz' \otimes \nabla v 
    \mbox{ \ \ \  in } \mathcal{D}'((0,T)\times \Omega).
\end{equation}
Summing up, the limit $(\xi,v)$ is
therefore a weak solution of \eqref{PRIM} with the physical pressure
$\xi^\gamma$ and satisfies the energy inequality
\eqref{eq:main-energy} in the sense of Definition \ref{def:weak-solution}.

Finally, we consider the dependence on the initial data. To establish \eqref{eq:main-density-additional} and \eqref{eq:momentum-cont}, we recall that, uniformly in $n$,
\[
\xi_n \in L^\infty(0,T;L^\gamma(G))
\qquad\text{and}\qquad
\xi_n v_n \in L^\infty\left(0,T;L^{\frac{2\gamma}{\gamma+1}}(\Omega)\right).
\]
Moreover, the weak formulation provides uniform bounds for the corresponding time derivatives in suitable Sobolev spaces of negative order, implying that 
\[
\partial_t \xi_n, \mbox{ and } \partial_t(\xi_n v_n)
\quad\text{are bounded in}\quad
L^p(0,T;W^{-1}_{p})
\]
for some $p>1$. Standard weak compactness and time-continuity arguments then yield the desired continuity with respect to the initial data.
This completes the proof of
Theorem~\ref{thm:main}.

\appendix

\section{Compactness under space--time mollification}
\label{sec:weighted-compactness}

This appendix establishes the weighted space--time compactness used in
Sections~\ref{sec:sequential-stability} and~\ref{sec:epsilon-limit}. The
available time regularity concerns the density and the momentum rather than the
velocity itself; nevertheless, it is sufficient to obtain compactness in the
kinetic-energy topology.
The regularisation is performed only in the variables $(t,x)$.
The vertical variable $z$ is not mollified since there is no need of it.

Let $\pi^x$ and $\pi^t$ be standard non-negative mollifiers and set
\begin{equation}
    \pi^x_h(x)
    =
    h^{-2}\pi^x(x/h),
    \quad
    \pi^t_\tau(t)
    =
    \tau^{-1}\pi^t(t/\tau).
\mbox{ with }
    S_h f
    :=
    \pi^x_h *_x f,
    \quad
    R_\tau f
    :=
    \pi^t_\tau *_t f,
\end{equation}
We write
\begin{equation}
    f_{\tau,h}
    :=
    R_\tau S_h f.
\end{equation}
Near $t=0,T$ we use a standard extension of the functions outside
$(0,T)$; this does not affect any of the estimates below.

We formulate the result for a sequence, since this is the form needed in
the compactness arguments.

\begin{lem}
\label{lem:J3}
Let $\gamma>2$, and let 
$\{(\xi_n,v_n)\}_{n\in\mathbb N}$
satisfy
\begin{equation}
\label{eq:app-basic-bounds}
\sup_n
\left(
\|\xi_n\|_{L^\infty(0,T;L^\gamma(G))}
+
\|\sqrt{\xi_n}\,v_n\|_{L^\infty(0,T;L^2(\Omega))}
+
\|v_n\|_{L^2(0,T;H^1(\Omega))}
\right)
<\infty .
\end{equation}
Assume moreover that, for some $p_0,p_1>1$ and some integer $m\geq1$, the terms 
\begin{equation}
\label{eq:app-time-density}
    \partial_t\xi_n
    \quad\mbox{ are uniformly bounded in}\quad
    L^{p_0}(0,T;W^{-1}_{p_0}(G)),
\end{equation}
and
\begin{equation}
\label{eq:app-time-momentum}
    \partial_t(\xi_n v_n)
    \quad\mbox{ unoformly bounded in the dual of}\quad
    L^{p_1'}(0,T;
    W^{m}_{p_1'}(G;H^1(0,1))).
\end{equation}

Then there exist constants $\alpha,\beta >0$ such that
\begin{equation}
\label{eq:weighted-moll-main}
\int_0^T\int_G
\xi_n(t,x)
\int_0^1
|v_n-(v_n)_{\tau,h}|^2(t,x,z)
\dz\dx\dt
\leq
C\left(
h^\alpha+\tau^\alpha h^{-\beta}
\right),
\end{equation}
uniformly in $n$. In particular, choosing 
   $ \tau=h^M$
with $M>0$ sufficiently large, implies 
\begin{equation}
\label{eq:weighted-moll-conv}
\sup_n
\int_0^T\int_G
\xi_n
\int_0^1
|v_n-(v_n)_{\tau(h),h}|^2
\dz\dx\dt
\longrightarrow0 \mbox{ \ \ as $h\to0$. \ }
\end{equation}

\end{lem}

\begin{proof}
We subdivide the proof into its  spatial and temporal parts.

\smallskip
\noindent
{\bf Step 1. Spatial regularisation.}
Let $q_\gamma
    :=
    \frac{2\gamma}{\gamma-1}$.
Since $\gamma>2$, we have $2<q_\gamma<4$. By H\"older's inequality,
\begin{equation}
\int_0^T\int_G
\xi_n
\int_0^1
|v_n-S_hv_n|^2\dz\dx\dt
\leq
\|\xi_n\|_{L^\infty_tL^\gamma_x}
\,
\|v_n-S_hv_n\|_
{L^2_tL^{q_\gamma}_xL^2_z}^2 .
\end{equation}
Note first 
\begin{equation}
    \|v_n-S_hv_n\|_{L^2_tL^2_xL^2_z}
    \leq
    Ch\|\nabla_Hv_n\|_{L^2((0,T)\times\Omega)}.
\end{equation}
On the other hand, Sobolev embeddings give for every finite $q$ that 
$\|v_n\|_{L^2_tL^q_xL^2_z}
    \leq
    C_q\|v_n\|_{L^2_tH^1(\Omega)}$.
Interpolation yields then 
\begin{equation}
\label{eq:app-spatial-error}
    \int_0^T\int_G
    \xi_n
    \int_0^1
    |v_n-S_hv_n|^2\dz\dx\dt
    \leq
    Ch^{\alpha_0}
\end{equation}
for some $\alpha_0>0$. 
The precise value of $\alpha_0$ is not relevant here.

\smallskip

\noindent
{\bf Step 2. Time translations.}
For $s>0$ set
\begin{equation}
    \delta_sv_n(t)
    :=
    v_n(t)-v_n(t-s),
\mbox{ \ \ and \ \ } 
    \delta_s\xi_n(t)
    :=
    \xi_n(t)-\xi_n(t-s).
\end{equation}
We also write $m_n:=\xi_nv_n$.
For $t$ away from the endpoints of the time interval,
\begin{equation}
\label{eq:time-difference-identity}
\xi_n(t)
|\delta_sv_n(t)|^2
=
\delta_sm_n(t)\cdot\delta_sv_n(t)
-
\delta_s\xi_n(t)\,
v_n(t-s)\cdot\delta_sv_n(t).
\end{equation}
This identity is understood pointwise in $(x,z)$.

The difficulty is that the factors
$\delta_sm_n$ and $\delta_s\xi_n$ possess time regularity only Sobolev spaces of negativde order.  We therefore replace the second
factor in \eqref{eq:time-difference-identity} by its horizontal
regularisation $S_h\delta_sv_n$.
The error introduced by this replacement is controlled by
\eqref{eq:app-spatial-error}. 

We now use the time regularity of the momentum. Since
\begin{equation}
    \delta_sm_n(t)
    =
    \int_{t-s}^t
    \partial_\tau m_n(\tau)\,d\tau,
\end{equation}
we have
\begin{equation}
\int
\delta_sm_n(t)\cdot
S_h\delta_sv_n(t)
\\
=
\int_{t-s}^t
\left\langle
\partial_\tau m_n(\tau),
S_h\delta_sv_n(t)
\right\rangle
\,d\tau .
\end{equation}
Only horizontal derivatives are created by $S_h$. Therefore, for a
suitable $\beta_1>0$,
\begin{equation}
\label{eq:test-momentum}
\|S_h\delta_sv_n(t)\|_
{W^{m,p_1'}_xH^1_z}
\leq
Ch^{-\beta_1}
\left(
\|v_n(t)\|_{H^1(\Omega)}
+
\|v_n(t-s)\|_{H^1(\Omega)}
\right).
\end{equation}
Combining
\eqref{eq:app-time-momentum} with \eqref{eq:test-momentum}
and applying H\"older's inequality in time gives, for some
$\alpha_2>0$,
\begin{equation}
\label{eq:time-momentum-estimate}
\big|
\int_0^T
\int_G\int_0^1
\delta_sm_n\cdot
S_h\delta_sv_n
\dz\dx\dt
\big|
\leq
C|s|^{\alpha_2}h^{-\beta_1}.
\end{equation}

We treat the second term in
\eqref{eq:time-difference-identity} similarly. After integration in $z$
define
\begin{equation}
    \Psi_{n,h,s}(t,x)
    :=
    \int_0^1
    v_n(t-s,x,z)
    \cdot
    S_h\delta_sv_n(t,x,z)\,dz .
\end{equation}
Since  $\displaystyle \delta_s\xi_n(t)
    =
    \int_{t-s}^t
    \partial_\tau\xi_n(\tau)\,d\tau$,
we obtain
\begin{equation}
\int_G
\delta_s\xi_n(t,x)\,
\Psi_{n,h,s}(t,x)\dx
=
\int_{t-s}^t
\left\langle
\partial_\tau\xi_n(\tau),
\Psi_{n,h,s}(t)
\right\rangle
\,d\tau .
\end{equation}
Notice that at this point the $z$-variable has already been integrated
out. Thus only the horizontal negative Sobolev estimate
\eqref{eq:app-time-density} is involved.

The product estimates in two horizontal dimensions, combined  with
$v_n\in L^2_tH^1(\Omega)$, give
\begin{equation}
\label{eq:test-density}
    \|\Psi_{n,h,s}(t)\|_{W^{1}_{p_0'}(G)}
    \leq
    Ch^{-\beta_2}a_n(t,s),
\end{equation}
where $\beta_2>0$ and $\int_0^T a_n(t,s)\,dt
    \leq C $
uniformly in $n$ and $|s|\leq1$.
Hence, for some $\alpha_3>0$,
\begin{equation}
\label{eq:time-density-estimate}
\big|
\int_0^T\int_G
\delta_s\xi_n\,
\Psi_{n,h,s}\dx\dt
\big|
\leq
C|s|^{\alpha_3}h^{-\beta_2}.
\end{equation}

Putting together
\eqref{eq:app-spatial-error},
\eqref{eq:time-momentum-estimate}, and
\eqref{eq:time-density-estimate}, and decreasing the positive exponents
if necessary, we obtain
\begin{equation}
\label{eq:time-translation-final}
\int_0^T\int_G
\xi_n(t,x)
\int_0^1
|\delta_sv_n(t,x,z)|^2\dz\dx\dt
\leq
C\left(
h^\alpha
+
|s|^\alpha h^{-\beta}
\right)
\end{equation}
for some $\alpha,\beta>0$.

\smallskip

\noindent
{\bf Step 3. Time mollification.}
By Jensen's inequality,
\begin{multline}
\int_0^T\int_G
\xi_n
\int_0^1
|v_n-R_\tau v_n|^2\dz\dx\dt
\leq
\int_{\mathbb R}
\pi^t_\tau(s)
\int_0^T\int_G
\xi_n(t,x)
\int_0^1
|v_n(t,x,z)-v_n(t-s,x,z)|^2
\dz\dx\dt\,ds .
\end{multline}
Using \eqref{eq:time-translation-final} and
$\operatorname{supp}\pi^t_\tau\subset\{|s|\leq C\tau\}$, and then again (\ref{eq:app-spatial-error})  we obtain
\begin{equation}
\label{eq:time-moll-final}
\int_0^T\int_G
\xi_n
\int_0^1
|v_n-R_\tau v_n|^2\dz\dx\dt
\leq
C\left(
h^\alpha+\tau^\alpha h^{-\beta}
\right).
\end{equation}

Combining this estimate with the spatial estimate
\eqref{eq:app-spatial-error}, and using that $S_h$ and $R_\tau$
commute, we arrive at
\begin{equation}
\int_0^T\int_G
\xi_n
\int_0^1
|v_n-(v_n)_{\tau,h}|^2\dz\dx\dt
\leq
C\left(
h^\alpha+\tau^\alpha h^{-\beta}
\right).
\end{equation}
Choosing $\tau=h^M$ with
$M\alpha>\beta$ 
proves \eqref{eq:weighted-moll-conv}.
\end{proof}

\begin{rmk}{\rm 
The previous lemma will be used in the proof of our main result in two slightly different forms. For the convenience  of the reader we 
formulate both of them in the following. 
Observe first that the weighted error has some spatial integrability
strictly above $L^1$. More precisely, for
\begin{equation}
    F_{n,\tau,h}(t,x)
    :=
    \xi_n(t,x)
    \int_0^1
    |v_n-(v_n)_{\tau,h}|^2(t,x,z)\dz,
\end{equation}
we obtain  the following consequence.}
\end{rmk}

\begin{cor}
\label{cor:weighted-mixed}
Under the assumptions of Lemma~\ref{lem:J3}, for every
$1<r<\gamma$, one can choose the mollification parameters
in \eqref{eq:weighted-moll-conv} such  that
\begin{equation}
\label{eq:weighted-mixed-small}
    \|F_{n,\tau(h),h}\|_{L^1(0,T;L^r(G))} \mbox{ \ \ with \ \ } h \to 0
     \mbox{ \ \ uniformly in $n$.}
\end{equation}
\end{cor}

\begin{proof}
Choose $s$ such that $r<s<\gamma$.
Since the horizontal dimension is two, we may choose $q<\infty$
sufficiently large so that
\begin{equation}
\label{eq:choice-q-s}
    \frac1s
    =
    \frac1\gamma+\frac2q.
\end{equation}
The Sobolev embedding gives that 
$v_n
\mbox{ is bounded in }
L^2(0,T;L^q(G;L^2(0,1)))$.
The same bound holds for $(v_n)_{\tau,h}$, uniformly in the mollification. Hence
$\|F_{n,\tau,h}\|_{L^1(0,T;L^s(G))}
    \leq C$.
On the other hand, Lemma~\ref{lem:J3} yields
$\|F_{n,\tau(h),h}\|_{L^1((0,T)\times G)}
    \longrightarrow0$.
Interpolating the $L^1_x$ and $L^s_x$ norms for every time and 
applying H\"older's inequality in time gives
\begin{equation}
    \|F_{n,\tau(h),h}\|_{L^1_tL^r_x}
    \leq
    C
    \|F_{n,\tau(h),h}\|_{L^1_{t,x}}^\vartheta
\end{equation}
for some $\vartheta\in(0,1)$. This proves the assertion of the corollary. 
\end{proof}

\begin{rmk}{\rm
W mention an application of Lemma A.1 to the fluctuation field. Recall that 
$\widetilde v_n
    =
    v_n-\un v_n$.
Since vertical averaging is the orthogonal projection onto the
$z$-independent functions, we have
\begin{equation}
    \int_0^1
    |\widetilde f|^2\dz
    \leq
    \int_0^1
    |f|^2\dz.
\end{equation}
Moreover, convolution in $(t,x)$ commutes with vertical averaging.
Consequently,
\begin{equation}
\xi_n
\int_0^1
\left|
\widetilde v_n-
(\widetilde v_n)_{\tau,h}
\right|^2\dz
\leq
\xi_n
\int_0^1
\left|
v_n-(v_n)_{\tau,h}
\right|^2\dz.
\end{equation}
and obtain therefore the following corollary. }
\end{rmk}

\begin{cor}[Compactness used for $J_3$]
\label{cor:J3}
Under the assumptions of Lemma~\ref{lem:J3},
\begin{equation}
\label{eq:J3-weighted-small}
\sup_n
\int_0^T\int_G
\xi_n
\int_0^1
\left|
\widetilde v_n-
(\widetilde v_n)_{\tau(h),h}
\right|^2
\dz\dx\dt
\longrightarrow0.
\end{equation}
Moreover, after possibly choosing $r>1$ smaller,
\begin{equation}
\label{eq:J3-mixed-small}
\big\|
\xi_n
\int_0^1
\left|
\widetilde v_n-
(\widetilde v_n)_{\tau(h),h}
\right|^2\dz
\big\|_{L^1_tL^r_x}
\longrightarrow0.
\end{equation}
\end{cor}

Note that this is precisely the estimate required for the term $J_3$ in
Section~\ref{sec:sequential-stability}. Indeed, by Cauchy--Schwarz in the vertical variable,
\begin{multline}
\big|
\xi_n
\int_0^1
\bigl(
\widetilde v_n-(\widetilde v_n)_{\tau,h}
\bigr)
\otimes
\bigl(
\widetilde v_n+(\widetilde v_n)_{\tau,h}
\bigr)
\dz
\big|
\leq
\big(
\xi_n
\int_0^1
\big|
\widetilde v_n-(\widetilde v_n)_{\tau,h}
\big|^2\dz
\big)^{1/2}
\big(
\xi_n
\int_0^1
\big|
\widetilde v_n+(\widetilde v_n)_{\tau,h}
\big|^2\dz
\big)^{1/2}.
\end{multline}
The first factor converges strongly to zero in a mixed space with
horizontal exponent strictly larger than one, whereas the second one is
uniformly bounded in such a space. Hence, for some $p>1$,
\begin{equation}
\label{eq:J3-stress-small}
\big\|
\xi_n
\int_0^1
\left[
\widetilde v_n\otimes\widetilde v_n
-
(\widetilde v_n)_{\tau,h}
\otimes
(\widetilde v_n)_{\tau,h}
\right]\dz
\big\|_{L^1(0,T;L^p(G))}
\longrightarrow0.
\end{equation}
Since the operator
 $(-\Delta_H)^{-1}\div_H\div_H$
is bounded on $L^p(G)$ for every $1<p<\infty$, this proves the
smallness of $J_3$ used in the effective-flux argument.

\subsection*{Application to the vertically averaged field}

Let $\chi\in L^2(0,1)$ be fixed and define
\begin{equation}
    V^\chi_n(t,x)
    :=
    \int_0^1
    \chi(z)v_n(t,x,z)\dz.
\end{equation}
Since the mollification acts only in $(t,x)$,
\begin{equation}
    (V^\chi_n)_{\tau,h}
    =
    \int_0^1
    \chi(z)(v_n)_{\tau,h}(t,x,z)\dz .
\end{equation}
Hence,
\begin{equation}
\label{eq:V-weighted-from-v}
\xi_n
\left|
V^\chi_n-(V^\chi_n)_{\tau,h}
\right|^2
\leq
\|\chi\|_{L^2(0,1)}^2
\,\xi_n
\int_0^1
|v_n-(v_n)_{\tau,h}|^2\dz.
\end{equation}
and  Lemma~\ref{lem:J3} and
Corollary~\ref{cor:weighted-mixed} imply
\begin{equation}
\label{eq:V-weighted-L1}
    \left\|
    \xi_n
    |V^\chi_n-(V^\chi_n)_{\tau(h),h}|^2
    \right\|_{L^1_tL^r_x}
    \longrightarrow0
\end{equation}
for a suitable $r>1$.

At the level of the artificial pressure we even obtain a better estimate.  Suppose, in addition, that
for some $a>2$,
\begin{equation}
\label{eq:additional-density-a}
    \sup_n
    \|\xi_n\|_{L^\infty(0,T;L^a(G))}
    <\infty.
\end{equation}
Choosing i$r=\frac{a}{a-1}>1$ in Corollary~\ref{cor:weighted-mixed} yields 
\bea
\label{eq:V-strong-L2}
\|\xi_n
(V^\chi_n-(V^\chi_n)_{\tau(h),h})\|_{L^2((0,T)\times G)}^2
&=
\int_0^T\int_G
\xi_n
\left[
\xi_n
|V^\chi_n-(V^\chi_n)_{\tau(h),h}|^2
\right]
\dx\dt
\\
&\leq
\|\xi_n\|_{L^\infty_tL^a_x}
\left\|
\xi_n
|V^\chi_n-(V^\chi_n)_{\tau(h),h}|^2
\right\|_{L^1_tL^{a/(a-1)}_x}
\longrightarrow0.
\eea
In particular, in the passage $\varepsilon\to0$ we may take $\chi=\mathbbm 1_\sigma$. We are allowed to take $a=\gamma$ with $\gamma >2$, since then $a/a-1<\gamma$, and all above estimates stay true. 
Thus, for
\begin{equation}
    V_{n,\sigma}
    =
    \int_0^1
    \mathbbm 1_\sigma(z)v_n(z)\dz
\mbox{ \ \ and \ \ }
    V_{n,\sigma,\eta}
    :=
    (V_{n,\sigma})_{\tau(\eta),\eta},
\end{equation}
we obtain
\begin{equation}
\label{eq:Vsigma-appendix}
    \|\xi_n
    (V_{n,\sigma}-V_{n,\sigma,\eta})\|_
    {L^2((0,T)\times G)}
    \longrightarrow0
\end{equation}
as $\eta\to0$, uniformly with respect to $n$ for every fixed
$\sigma>0$.

Estimate \eqref{eq:Vsigma-appendix} presents  the  compactness estimate
used in the two-dimensional transport block in the passage
$\varepsilon\to0$.

\vspace{.3cm}\noindent
\textbf{Declaration} 

\vspace{.1cm}\noindent
\textbf{Conflict of interest} The authors have no conflict of interest
to declare that are relevant to the content of this article.

\end{document}